\documentclass[12pt]{amsart}

\usepackage[all]{xy}
\usepackage{fullpage}
\usepackage{latexsym}
\usepackage{amsmath}
\usepackage{amsfonts}
\usepackage{amssymb}
\usepackage{amsthm}
\usepackage{eucal}
\usepackage{mathrsfs}
\usepackage{graphicx}
\usepackage{graphics}
\usepackage{epstopdf}
\usepackage{amscd}
\usepackage{hyperref}
\usepackage{url}
\usepackage{color}
\usepackage{cancel}
\usepackage{enumerate}
\usepackage{amsmath,amsthm}
\usepackage{amssymb}
\usepackage{epsfig}
\usepackage{xy}
\usepackage{tikz}

\newtheorem{thm}{Theorem}[section]

\newtheorem{lemma}[thm]{Lemma}
\newtheorem{lem}[thm]{Lemma}

\newtheorem{prop}[thm]{Proposition}
\newtheorem{conjecture}[thm]{Conjecture}
\newtheorem{thm-dfn}[thm]{Theorem-Definition}

\theoremstyle{definition}
\newtheorem{definition}[thm]{Definition}

\numberwithin{equation}{section}

\theoremstyle{remark}
\newtheorem{remark}{Remark}[section]
\newtheorem{example}[remark]{Example}

\newcommand{\fg}{{\mathfrak g}}
\newcommand{\ft}{{\mathfrak t}}

\newcommand{\fp}{{\mathfrak p}}

\newcommand{\fc}{{\mathfrak c}}
\newcommand{\fk}{{\mathfrak k}}

\newcommand{\bC}{{\mathbb C}}

\newcommand{\bG}{{\mathbb G}}

\newcommand{\mE}{\mathcal{E}}

\newcommand{\on}{\operatorname}

\newcommand{\ra}{\rightarrow}

\newcommand{\is}{\simeq}

\newcommand{\Loc}{\on{Loc}}
\newcommand{\Bun}{\on{Bun}}

\newcommand{\quash}[1]{}  %%Anything in \quash is ignored
\newcommand{\nc}{\newcommand}

\newcommand{\bbA}{{\mathbb A}}

\newcommand{\bbC}{{\mathbb C}}

\newcommand{\bbG}{{\mathbb G}}
\newcommand{\bbH}{{\mathbb H}}

\newcommand{\bbP}{{\mathbb P}}

\newcommand{\bbR}{{\mathbb R}}

\newcommand{\calC}{{\mathcal C}}

\newcommand{\calE}{{\mathcal E}}
\newcommand{\calF}{{\mathcal F}}

\newcommand{\calL}{{\mathcal L}}
\newcommand{\calM}{{\mathcal M}}

\newcommand{\calO}{{\mathcal O}}
\newcommand{\calP}{{\mathcal P}}

\nc{\al}{{\alpha}} \nc{\be}{{\beta}} \nc{\ga}{{\gamma}}
\nc{\ve}{{\varepsilon}} \nc{\Ga}{{\Gamma}} %\nc{\la}{{\lambda}}
\nc{\La}{{\Lambda}}
\nc{\ho}{\text{hol}}

\nc{\ad }{{\on{ad }}}

\nc{\aff}{{\on{aff}}} \nc{\Aff}{{\mathbf{Aff}}}

\nc{\der}{{\on{der}}}

\nc{\diag}{{\on{diag}}}

\nc{\Fl}{{\calF\ell}}

\newcommand{\Gr}{{\on{Gr}}}
\nc{\Hg}{{\on{Higgs}}}

\newcommand{\id}{{\on{id}}}
\nc{\Id}{{\on{Id}}}

\nc{\Ind}{{\on{Ind}}}

\nc{\Op}{{\on{Op}}}

\newcommand{\pr}{{\on{pr}}}

\nc{\res}{{\on{res}}}
\newcommand{\sgn}{{\on{sgn}}}

\nc{\tr}{{\on{tr}}}

\newcommand{\GL}{{\on{GL}}}
\nc{\GSp}{{\on{GSp}}} \nc{\GU}{{\on{GU}}} \nc{\SL}{{\on{SL}}}
\nc{\SU}{{\on{SU}}} \nc{\SO}{{\on{SO}}}

\nc{\nh}{{\Loc_{J^p}(\tau')}}
\nc{\bnh}{{\Loc_{\breve J^p}(\tau')}}

\nc{\bU}{{\overline{U}}} \nc{\IC}{{\on{IC}}}

\newcommand{\beqn}{\begin{equation*}}
\newcommand{\eeqn}{\end{equation*}}

\newcommand{\beq}{\begin{equation}}
\newcommand{\eeq}{\end{equation}}

\tikzset{node distance=2em, ch/.style={circle,draw,on chain,inner sep=2pt},chj/.style={ch,join},every path/.style={shorten >=4pt,shorten <=4pt},line width=1pt,baseline=-1ex}

\quash{
\setlength{\parskip}{1ex}
\setlength{\oddsidemargin}{0in}
\setlength{\evensidemargin}{0in}
\setlength{\textwidth}{6.5in}
\setlength{\topmargin}{-0.15in}
\setlength{\textheight}{8.6in}
\topmargin-0.5cm \textheight22cm \oddsidemargin1.2cm \textwidth14cm}
\begin{document}
\title{Geometric Langlands on the Twistor $\mathbb P^1$ and relative derived Satake
}

         \author{Tsao-Hsien Chen}
         \dedicatory{Dedicated to Victor Ginzburg’s 70th birthday}
        \address{School of Mathematics, University of Minnesota, Twin cities, Minneapolis, MN 55455 }
         \email{chenth@umn.edu}
\thanks{}
\thanks{}

\maketitle   
\begin{abstract}
We outline an approach to geometric Langlands on the twistor $\mathbb P^1$ via relative Langlands duality. We propose a relative version of the derived Satake equivalence that provides a spectral description of the equivariant derived category of loop symmetric spaces in terms of minimal $K$-types for the dual groups. We observe that, when combined with the Matsuki equivalence for loop groups and Koszul duality, the relative derived Satake equivalence yields a version of geometric Langlands on the twistor $\mathbb P^1$. We introduce the quasi-compact Whittaker sheaf and formulate a conjectural compatibility with Whittaker normalization. We further formulate loop-rotation-equivariant versions of these conjectures, which provide a constructible realization of Harish-Chandra modules. Finally, we discuss several known and new results that provide evidence for these conjectures.

\end{abstract} 
\setcounter{tocdepth}{1} 
\setcounter{tocdepth}{2} 
\tableofcontents

\section{Introduction}
One of the foundational results in Langlands duality for reductive groups is the geometric Satake equivalence, which describes the category of equivariant perverse sheaves on the affine Grassmannian of a reductive group $G$ in terms of finite-dimensional representations of the Langlands dual group $G^\vee$, see \cite{Lu,G1,BD,MV}. Its generalization, the derived Satake equivalence, provides a description of the entire equivariant derived category in terms of coherent sheaves on the cotangent bundle $T^*G^\vee$, see \cite{BF}. There is also a loop-rotation-equivariant version of the derived Satake equivalence, in which Harish-Chandra bimodules and the quantized Toda lattice for $G^\vee$ naturally appear. In \cite{La}, it was observed that, when combined with the Radon transform for loop groups and Koszul duality, the derived Satake equivalence yields a version of geometric Langlands on the complex projective line $\mathbb P^1$.

In these notes, we propose a conjectural generalization of this picture to the setting of twistor and relative Langlands duality. We formulate a relative version of the derived Satake equivalence that provides a spectral description of the equivariant derived category of loop symmetric spaces $L^\theta X$ in terms of coherent sheaves on the cotangent bundle $T^*X^\vee$ of the dual symmetric space $X^\vee$. We further formulate loop rotation equivariant versions of these conjectures, which provide a constructible realization of Harish-Chandra modules. We then observe that, when combined with the Matsuki equivalence for loop groups \cite{CY3,CNY} (a real-group analogue of the Radon transform) and Koszul duality, the conjectural relative derived Satake equivalence yields a version of geometric Langlands on the twistor $\mathbb P^1$.

We address the issue of the absence of a compatible real spin structure on the twistor $\mathbb P^1$ by introducing the quasi-compact Whittaker sheaf.\footnote{The author learned about the issue of spin structures in twistor Langlands from David Nadler. See also \cite{Cl}.} We construct the spectral action and formulate a conjectural Whittaker normalization compatibility. A notable feature of our proposal is that the Whittaker sheaf in geometric Langlands on the twistor $\mathbb P^1$ is supported on the moduli of twistor bundles associated with quasi-compact real forms, rather than on those associated with quasi-split real forms, as the analogy with the non-Archimedean setting in \cite{FS,Z2} might suggest.

The interpretation of the real local Langlands correspondence in terms of geometric Langlands on the twistor $\mathbb P^1$ was first introduced in \cite{BZN}. A different approach has been considered more recently in \cite{S}. Our proposal is primarily motivated by the relative Langlands dual realization of $T^*X^\vee$ established in \cite{C}, together with the relative geometric Satake equivalence and its relation to Vogan's theory of
minimal $K$-types studied in \cite{CY2,CY4}. Through Koszul--Matsuki duality, our proposal can also be viewed as an unramified version of the framework in \cite{BZN}.

A remarkable feature of our proposal is that the roles of the automorphic and spectral sides are interchanged: bundles on the twistor $\mathbb P^1$ are identified with tempiric Langlands parameters for $G$, while coherent sheaves on the spectral side are interpreted in terms of minimal $K$-types for $G^\vee$ (see \cite{CY4}). This is reminiscent of Vogan duality \cite{V}.

Finally, we discuss several known and new results that provide evidence for these conjectures, including the relative derived Satake equivalence for quasi-split blocks, 
a relative Langlands dual realization of 
Harish-Chandra modules for quasi-split real forms,
and instances of twistor Langlands for the real forms $\on{U}(p,q)$, $\GL_1(\bbH)$, and $\GL_2(\bbR)$. 
We emphasize that the proofs of these results rely crucially on the affine Lusztig--Vogan theory developed in \cite{CY1,CY2}.

\subsection{Organization}
In Section \ref{RDS}, we recall some basic results on loop symmetric spaces and 
connections between 
relative geometric Satake equivalence and 
 minimal $K$-types. We 
formulate a relative version of the derived Satake equivalence.

In Section \ref{GLT}, we introduce  and establish some basic results on principal bundles and Betti local systems on the twistor $\mathbb P^1$. We construct the spectral action
and its variants.
We introduce the quasi-compact Whittaker sheaves and formulate a version of geometric Langlands on the twistor $\mathbb P^1$.

In Section \ref{Duality}, we review Matsuki duality for loop groups and Koszul duality, and formulate a compatibility with Whittaker normalization.

Finally, in Section \ref{Examples}, we discuss 
relative derived Satake equivalence for quasi-split blocks,
a relative Langlands dual realization of Harish-Chandra modules,
and twistor Langlands 
for real forms of $\GL_n$.

\subsection{Acknowledgements} 
Our work has been profoundly influenced by Ginzburg's ideas and his foundational contributions to geometric Langlands duality, particularly those in \cite{G1,G2}. We dedicate this work to him on the occasion of his 70th birthday, with our deepest gratitude.

The influence of the work of Bezrukavnikov-Finkelberg, Ben-Zvi-Sakellaridis-Venkatesh, Lafforgue, Nadler, and Vogan on this paper will be apparent to the reader. The author's collaborations with David Nadler and Lingfei Yi have been essential to the development of the ideas presented in this paper. The author would also like to thank Jeffrey Adams, Lucas Mason-Brown, Dougal Davis, Sanath K. Devalapurkar, Mark Macerato, Lue Pan, Yiannis Sakellaridis, Jeremy Taylor, Akshay Venkatesh, Zhiwei Yun, and Xinwen Zhu for helpful discussions.

The research of T.-H.~Chen is supported by NSF grant DMS-2143722 and a Simons Fellowship in Mathematics.

\section{Relative Satake equivalence}\label{RDS}

\subsection{Involutions on reductive groups}
Let $G$ be a connected reductive group over $\mathbb C$, and let $\theta_0:G\to G$ be an involution.
Let 
$X=\{g|g\theta_0(g)=e\}$ be the associated symmetric space.
The group $G$ acts on $X$ by the $\theta_0$-conjugation $g\cdot x=gx\theta_0(g)^{-1}$.

We say that  an involution $\theta_0:G\to G$  is quasi-split if there exists a Borel subgroup $B$ such that 
$B\cap \theta_0(B)=T$ is a maximal torus.
A quasi-split involution $\theta_0$ is called split if  $\theta_0(t)=t^{-1}$ for all $t\in T$.
Following \cite[Remark 8.13]{AT}, we say that  an involution of $G$ is distinguished if it fixes a pinning of $G$.

We say
two involutions $\theta_0$ and $\theta_0'$
are in the same $G$-conjugacy class 
if $\theta_0'=\on{Ad}_g\circ\theta_0\circ\on{Ad}_{g^{-1}}$ for some $g\in G$. 
We say
two involutions $\theta_0$ and $\theta_0'$
are in the same inner class 
if $\theta_0'=\on{Ad}_g\circ\theta_0$
for some $g\in G$. 
We say
two involutions $\theta_0$ and $\theta_0'$
are in the same pure inner class 
if $\theta_0'=\on{Ad}_g\circ\theta_0$
for some $g\in G$ satisfying  $g\theta_0(g)=1$.

It is known that 
each inner class of involutions contains a unique $G$-conjugacy class of quasi-split involutions, and a  unique $G$-conjugacy class of distinguished involutions.

\subsection{Loop symmetric  spaces}
We denote by $F=\mathbb C((t))$
and $\calO=\mathbb C[[t]]$ the Laurent and Taylor series rings. Let $LG$ and $L^+G$ be the 
loop group and arc group of $G$ respectively. We have $LG(\mathbb C)=G(F)$
and $L^+G(\mathbb C)=G(\calO)$.
Let $\theta_0:G\to G$ be an involution.
It induces a twisted involution on the loop group
\[\theta:LG\to LG,\ \ \theta(\gamma(t))=\theta_0(\gamma(-t)).\]
The loop symmetric space is defined as 
the anti-fixed points
\[L^\theta X=\{\gamma\in G(F)|\gamma\theta(\gamma)=e
\}\]
The loop group $LG$ acts on $L^\theta X$ by the $\theta$-conjugation action 
$g\cdot\gamma=g\gamma\theta(g)^{-1}$.
According to   \cite{CY2},
    the action map
$LG\to L^\theta X, \gamma\to \gamma\theta(\gamma)^{-1}$
induces a bijection 
\[G(F)/G(F)^\theta\cong L^\theta X(\mathbb C).\]

\begin{example}\label{F'}
(1)
Let  
$F'=\mathbb C((t^2))\subset F$ be the subfield of Laurent series with variable in $t^2$.
Assume $\theta_0=\id$. We have
$G(F)^\theta= G(F')$ and 
$L^\theta X(\mathbb C)\cong  G(F)/G(F')$.

(2) 
Consider the split involution $\theta_0(g)=(g^t)^{-1}$ of $G=\GL_n$, with fixed subgroup
$\GL_n^{\theta_0}\cong\on{O}_{n}$.
We have $\GL_n(F)^\theta\cong U_n(F')$
and $L^\theta X(\bC)\cong\GL_n(F)/U_n(F')$.

\end{example}

We recall some basic properties of loop symmetric spaces:

\begin{lemma}\label{theta=theta'}
(1) Both
$X$ and $L^\theta X$
depend only on the pure inner class of $\theta_0$. More precisely, if 
$\theta_0'=\on{Ad}_g\circ\theta_0$,
$g\theta_0(g)=e$,  then $x\mapsto xg^{-1}$ and $\gamma\mapsto\gamma g^{-1}$
define equivariant isomorphisms $X\cong X'$ and
$L^{\theta}X\cong L^{\theta'}X$ for $G$ and $LG$, respectively.

(2)
 Assume $Z(G)$ is connected.
Then $L^\theta X$ only depends on the inner class of $\theta_0$. That is, if
$\theta_0'=\on{Ad}_g\circ\theta_0$ for some 
$g\in G$, then there is an $LG$-equivariant isomorphism $L^{\theta} X\cong L^{\theta'} X$.
\end{lemma}
\begin{proof}
Let $\theta'=\on{Ad}_g\circ\theta$ be an involution in the inner class of $\theta$
with
 $z=g\theta_0(g)$. If there exists $r\in LZ(G)$ satisfying
$r\theta(r)=z$, then $\gamma\mapsto r\gamma g^{-1}$ is an
$LG$-equivariant isomorphism 
$L^{\theta} X\cong L^{\theta'} X$,
with inverse  $\gamma'\mapsto r^{-1}\gamma'g$.
For (1), take $r=1$. 
For (2), $Z(G)$ is a complex torus and $z\in Z(G)^{\theta_0}$.
Choose $s\in Z(G)$ with $s^2=z$. Then $\epsilon=s\theta_0(s)^{-1}$
has order dividing two in the subtorus
$A=(1-\theta_0)Z(G)\subset Z(G)$, on which $\theta_0$ acts by inversion.
Choose $\lambda\in X_*(A)$ with $\lambda(-1)=\epsilon$.
The loop $r=s\lambda(t)$ has
$r\theta(r)=s\theta_0(s)\lambda(-1)=s^2=z$, as required. Part (2) follows.
\end{proof}

\begin{example}\label{GL Sp}
For $n\geq1$, let $J_n\in\GL_n$ be the antidiagonal matrix
with $(J_n)_{i,n+1-i}=(-1)^{i-1}$. Thus
$J_n^t=(-1)^{n-1}J_n$ and $J_n^2=(-1)^{n-1}I_n$.
Consider $G=\GL_{2m}$ with its standard pinning.
The distinguished involution
\[
 \theta_0(g)=J_{2m}(g^t)^{-1}J_{2m}^{-1}
\]
is in the inner class of the split involution
$\theta'_0(g)=(g^t)^{-1}$, with fixed subgroup
$G^{\theta_0}\cong\on{Sp}_{2m}$.
Indeed, $\theta'_0=\on{Ad}_{J_{2m}^{-1}}\circ\theta_0$ and
$J_{2m}^{-1}\theta_0(J_{2m}^{-1})=-I_{2m}$.
Taking $r(t)=tI_{2m}$ gives $r\theta(r)=-I_{2m}$ and hence
the explicit $LG$-equivariant isomorphism
\[
 L^\theta X\xrightarrow{\sim}L^{\theta'}X,
 \qquad \gamma(t)\longmapsto t\gamma(t)J_{2m}.
\]
\end{example}

Recall the notion of placid ind-schemes 
and dimension theory on them in \cite[Appendix A]{CY1}. 
In particular,
a dimension theory for a placid ind-scheme  $Y$
is an assignment  
to  each locally equidimensional placid subscheme 
$S\subset Y$
a locally constant function
$\delta_{S}:S\to\mathbb Z$
such that for any finitely presented locally closed 
embedding $S\subset S'\subset Y$ we have 
\begin{equation}\label{dim_S/S'}
\delta_{S}-\delta_{S'}|_{S}=\on{dim}_{S/S'}:S\to\mathbb Z,
\end{equation}
here
$\dim_{S/S'}:S\to\mathbb Z$ 
is the dimension function associated to 
the inclusion $S\subset S'$.
If $S$ is equidimensional, 
we will  write $\delta(S)$ for the common value of $\delta_S$.

In \cite[Section 4]{CY2}, 
we establish the following basic geometric results:

\begin{lemma}\label{basic}
(1) $L^\theta X$ is an $L^+G$-placid ind-scheme. That is, there is a presentation 
    $L^\theta X\cong\on{colim}_{i\in I} Y_i$
    where each $Y_i$ is an $L^+G$-stable placid scheme and the transition maps $Y_i\to Y_{i'}$
    are finitely presented closed embeddings.

(2) The placid ind-scheme $L^\theta X$ admits a dimension theory.
\end{lemma}

\subsection{Relative Satake category}
In this note
we consider the $!$-sheaf theory 
on placid ind-stacks; that is, we use $!$-pullbacks to define the sheaf theory on placid stacks (see, e.g., \cite[A.5]{CY1}).

The \emph{derived relative Satake category} is the co-complete dg category
$D(L^+G\backslash L^\theta X)$ of constructible complexes of
$\mathbb C$-vector spaces on the quotient placid ind-stack
$L^+G\backslash L^\theta X$ in the classical topology.
According to \cite[Lemma 14]{CY2}, every $L^+G$-equivariant local system on a spherical
orbit 
is equivariant under the 
double loop rotation action
$\widetilde{\mathbb G}_m$ on $LG$ and $L^\theta X$:
\[
 \widetilde r_z\gamma(t)=\gamma(z^2t).
\]
We denote the corresponding equivariant category by
$D(L^+G\rtimes\widetilde{\mathbb G}_m\backslash L^\theta X)$.
We denote by $D_c(L^+G\backslash L^\theta X)$
(resp. $D_c(L^+G\rtimes\widetilde{\mathbb G}_m\backslash L^\theta X)$)
the full category of constructible complexes that
are extensions by zero off of substacks.

One can likewise consider the $*$-sheaf theory or the $!*$-sheaf theory on placid ind-stacks using the $*$ or $!*$-pullbacks. Thanks to the existence of a dimension theory established in Lemma \ref{basic}(2), these three sheaf theories on $L^\theta X$ are equivalent. Moreover, the $!*$-theory carries a canonical perverse t-structure, which, under these equivalences, induces perverse t-structures on the $!$- and $*$-sheaf theories by transport of structure, see \cite[Lemma 103 and A.7]{CY1}.
We will fix a dimension theory 
$\delta$
of $L^\theta X$  and
denote by  \[\on{Perv}_\delta(L^+G\backslash L^\theta X)\subset D(L^+G\backslash L^\theta X)\] 
the abelian heart of $L^+G$-equivariant 
perverse sheaves on $L^\theta X$, to be called the 
\emph{abelian relative Satake category}.
In \cite[Theorem 36]{CY2}, we establish the following:

\begin{prop}\label{semi}
    The abelian category $\on{Perv}_\delta(L^+G\backslash L^\theta X)$ is semisimple.
\end{prop}

The key ingredients in the proof of Proposition \ref{semi} include a parity vanishing property of $\IC$-complexes of $L^+G$-orbits in $L^\theta X$ and a construction of symplectic transversal slices for those orbits, see \cite[Proposition 19 and Theorem 32]{CY2}.

\begin{remark}
Note that 
in the untwisted setting of the loop space $LX$ of $X$ treated in \cite{CY1},
    the corresponding abelian relative Satake category 
    $\on{Perv}_\delta(L^+G\backslash LX)$ might not be  semisimple, see, e.g., \cite[Remark 8.9]{CY1}. 
\end{remark}

\subsection{Dual symmetric varieties}\label{dual sym space}
We fix a $\theta_0$-stable Borel pair $(T,B)$ of $G$.
Let $G^\vee$ be the dual group over $\mathbb C$
with the 
 pinning $(G^\vee,B^\vee,T^\vee,\{x^\vee_\alpha\}_{\alpha\in\Delta})$
coming from the geometric Satake (see, e.g., \cite[Theorem 5.3.23]{Z1}).
Let $G^\vee_{ad}$ be the adjoint group and 
let $\rho_{ad}:\bG_m\to G^\vee_{ad}$ be the half sum of positive 
co-roots.
Let $\psi(G,B,T)$ (resp. $\psi(G^\vee,B^\vee,T^\vee)$) be the based root datum of $G$ (resp. $G^\vee$). 
The involution $\theta_0$ defines an involution $\theta_{\psi}\in\on{Aut}(\psi(G,B,T))$
and we let 
$\theta^\vee_{\psi}\in \on{Aut}(G^\vee)$ be the image of $\theta_\psi$ along
the composed map
\[
\on{Aut}(\psi(G,B,T))\is\on{Aut}(\psi(G^\vee,B^\vee,T^\vee))\is\on{Aut}(G^\vee,B^\vee,T^\vee,\{x^\vee_\alpha\}_{\alpha\in\Delta})\subset\on{Aut}(G^\vee)
\]
Let $\on{Chev}_{G^\vee}\in\on{Aut}(G^\vee)$
be the \emph{Chevalley involution} of $G^\vee$, that is,  the
 unique  pinned automorphism of $G^\vee$
acting as $t\to w_0(t^{-1})$ of $T^\vee$, where $w_0$ is the longest element 
in the Weyl group.
We define 
the \emph{dual involution} of $\theta_0$
as the composition
\[\theta^\vee:=\on{Ad}_{\rho_{\ad}(-1)}\circ\on{Chev}_{G^\vee}\circ\theta^\vee_{\psi}\in\on{Aut}(G^\vee)\]

\begin{lemma}\label{dual involution}
$\theta^\vee$ is quasi-split.
\end{lemma}
\begin{proof}
 Note that $\theta^\vee$ preserves 
 $(T^\vee,B^\vee)$ and satisfies $\theta^\vee(x^\vee_\alpha)=\on{Ad}_{\rho_{ad}(-1)}(x^\vee_{\theta^\vee(\alpha)})=-x^\vee_{\theta^\vee(\alpha)}$.
 Then by the quasi-split criterion in \cite[Proposition 9]{P}, we conclude that $\theta^\vee$ is quasi-split.

\end{proof}

We will call the associated symmetric space
$X^\vee=\{g\in G^\vee|g\theta^\vee(g)=e\}$
 the dual symmetric 
space.
There is an alternative definition of $X^\vee$.
We define the dual group of $X$  as the semidirect product 
\begin{equation}\label{dual group of X}
G^L_{\theta}:=G^\vee\rtimes_{\theta^\vee}\mu_2
\end{equation}
where the nontrivial element $-1\in\mu_2$ acts by 
$\theta^\vee$.
We have a short exact sequence 
\[1\to G^\vee\ra G^L_{\theta}\ra \mu_2\to 1\]
and we write
$G^L_{\theta,-1}$
for the pre-image of $-1$ under the projection map $G^L_{\theta}\ra \mu_2$.  
Introduce
\[X^L_{\theta}=\{h\in G^L_{\theta,-1}|h^2=e\}\]
Then a direct computation shows that the assignment 
$g\to h=(g,-1)$ defines an isomorphism
\[X^\vee\is X^L_{\theta}\]

According to \cite[Section 9]{R},
there are only a finite number of  $G^\vee$-orbits on 
$X^\vee$
and each  $G^\vee$-orbit on $X^\vee$ is closed. 
Let $I$ be the set of twisted $G^\vee$-orbits on $X^\vee$
and write 
\begin{equation}\label{orbits}
    X^\vee=\bigsqcup_{i\in I} X_i^\vee
\end{equation}
for the orbit decomposition. 
Any $x\in X^\vee$ defines an involution $\theta_x^\vee(g)=x\theta^\vee(g)x^{-1}$
on $G^\vee$ and
$\theta_x$ is isomorphic to $\theta_y$
if $x,y\in X^\vee_i$. We will fix representatives 
$x_i\in X^\vee_i$ for each orbit and write 
$\theta^\vee_i=\theta^\vee_{x_i}$ and  $K^\vee_i$ for the corresponding 
involutions and symmetric subgroups.
We have an isomorphism 
$X^\vee_i\is G^\vee/K_i^\vee$.
For the  orbit $i_e$ through the unit 
$e$,
we will take the unit $x_{i_e}=e\in X^\vee$ to be the representative. 
We have  
$\theta^\vee_e=\theta^\vee$ and by Lemma \ref{dual involution} the fixed point
\[K^\vee:=K^\vee_{i_e}=(G^\vee)^{\theta^\vee}\]
is a quasi-split symmetric subgroup
and the corresponding orbit
\begin{equation}\label{G/K}
    X^\vee_e:=X^\vee_{i_e}\cong G^\vee/K^\vee
\end{equation}
is a quasi-split symmetric space.

\begin{example}\label{example GL_n dual}
(1) If $\theta_0$ is split, then
$\theta^\vee_\psi=\on{Chev}_{G^\vee}$ and
$\theta^\vee=\on{Ad}_{\rho_{ad}(-1)}$.
For $\theta_0=\on{id}$, we have $\theta^\vee_\psi=\on{id}$ and
$\theta^\vee=\on{Ad}_{\rho_{ad}(-1)}\circ\on{Chev}_{G^\vee}$.

(2)
Consider the case $G=\on{SL_2}$, $G^\vee=\on{PGL}_2$.
All automorphisms of $\on{SL_2}$ are inner
and 
we have $\theta^\vee=\on{Ad}_{\rho_{ad}(-1)}$ and 
$G^L_{\theta}=\on{PGL}_2\rtimes_{\theta^\vee}\mu_2\is \on{PGL}_2\times\mu_2$ where 
the last isomorphism is given by 
$(g,a)\to (g\rho_{ad}(a),a)$.
We have 
\[X^\vee=X^\vee_{\diag(1,1)}\sqcup X^\vee_{\diag(-1,1)}=(\on{PGL}_2/\on{O}_2)\sqcup (\on{PGL}_2/\on{PGL}_2=\on{pt})\]  consisting of two twisted-$\on{PGL}_2$ orbits through $\diag(1,1)$ and $\diag(-1,1)$.

(3) For $G=G^\vee=\GL_n$ with the standard pinnings, the pinned
involutions are the identity map $\on{id}$ and the Chevalley involution $\on{Chev}_{G^\vee}(g)=J_n(g^{t})^{-1}J_n^{-1}$.
Here $J_n$ is as in Example~\ref{GL Sp}. 
The element $s_n=\on{diag}((-1)^{n-1},(-1)^{n-2},\ldots,1)$
provides a lift of
$\rho_{\ad}(-1)$ to $\GL_n$ with $s_n^2=1$
and hence $\on{Ad}_{\rho_{\ad}(-1)}=\on{Ad}_{s_n}$.

In the inner class of $\on{id}$, we have 
$
 \theta^\vee(g)=s_nJ_n(g^{t})^{-1}(s_nJ_n)^{-1}$ and $G^L_\theta=\GL_n\rtimes_{\theta^\vee}\mu_2$
and the dual symmetric space \[
 X^\vee\is\GL_n/\on{O}_n\]
is the single twisted orbit.

In the inner class of $\on{Chev}_{G^\vee}$, we have
$
 \theta^\vee(g)=s_ngs_n^{-1}$ and $
 G^L_\theta\is\GL_n\times\mu_2$
and 
\[X^\vee=\bigsqcup_{p,q\geq0,\ p+q=n}X^\vee_{p,q},\qquad
 X^\vee_{p,q}\is\GL_n/(\GL_p\times\GL_q),
\]
with representatives $x_{p,q}=\on{diag}(I_p,-I_q)s_n$ and
$n+1$ orbits indexed by ordered pairs $(p,q)$.
For $n=2$, $s_2=\on{diag}(-1,1)$ and
\begin{equation}\label{components}
    X^\vee\is(\GL_2/T^\vee)\sqcup\{s_2\}\sqcup\{-s_2\},
\end{equation}
where $T^\vee=\GL_1\times\GL_1\subset\GL_2$
is the dual diagonal torus.
\end{example}

\begin{remark}
Note that the dual involution $\theta^\vee$, and hence the dual symmetric space $X^\vee$ and the dual group $G^L_{\theta}$, depend only on the inner class of $\theta_0$, since the same is true of $\theta^\vee_{\psi}$. In Section \ref{Betti}, we will give a geometric interpretation of the construction of the dual involution.

\end{remark}

\subsection{Relative geometric Satake and minimal $K$-types}
For the rest of Section \ref{RDS}, we assume 
$\theta_0$ is a distinguished involution, that is,
it fixes a pinning $(G,B_0,T_0,\{x_\alpha\}_{\alpha\in\Delta})$
of $G$.

Let $\on{Irr}(\on{Perv}_\delta(L^+G\backslash L^\theta X))$
be the set of irreducible objects in the abelian relative Satake category and let $\on{Irr}(\check K_i)$
be the set of isomorphism classes of irreducible finite-dimensional representations of $\check K_i=(G^\vee)^{\theta^\vee_i}$, $i\in I$ (recall that $I$ is the set of $G^\vee$-orbits on $X^\vee$).
Using the notion of tempiric Langlands parameters and 
Vogan’s theory of minimal K-types \cite{AA,V}, it is shown in  \cite{CY4} that 
each irreducible $\IC$-complex $\IC(\calL)\in\on{Irr}(\on{Perv}_\delta(L^+G\backslash L^\theta X))$
with coefficients in an irreducible equivariant local system $\calL$  corresponds to a unique irreducible
tempiric Harish-Chandra module $\pi_\calL$ for $G^\vee$ and the assignment sending 
$\IC(\calL)$ to the minimal $K$-type 
$\on{MKT}(\pi_{\calL})$ of $\pi_\calL$
defines a bijection
\beq\label{K-types}
\on{Irr}(\on{Perv}_\delta(L^+G\backslash L^\theta X))\longleftrightarrow\bigsqcup_{i\in I}\on{Irr}(\check K_i),\ \ \IC(\calL)\longleftrightarrow \on{MKT}(\pi_{\calL})
\eeq
The semi-simplicity in Proposition  \ref{semi}
together with the bijection \eqref{K-types}
implies the following version of  relative geometric Satake equivalence:
\begin{thm}\cite[Theorem 37]{CY2}\label{ab RL}
There is a lifting of the 
 bijection in~\eqref{K-types} 
to an equivalence 
of abelian categories
\[\on{Perv}_\delta(L^+G\backslash L^\theta X)\cong\bigoplus_{i\in I}\on{Rep}(K_i^\vee).\] 
\end{thm}

In a forthcoming work
\cite{CY5}, we upgrade the abelian equivalence in Theorem \ref{ab RL} to an equivalence of $\on{Rep}(G^\vee)$-module categories.
To this end,
recall the celebrated abelian Satake equivalence
\[\on{Perv}(L^+G\backslash LG/L^+G)\cong\on{Rep}(G^\vee),\ \  \ \ \ \IC_V\longleftrightarrow V\]
between $L^+G\times L^+G$-equivariant perverse sheaves 
$\on{Perv}(L^+G\backslash LG/L^+G)$ 
on $LG$ and the tensor category $\on{Rep}(G^\vee )$
of finite-dimensional representations of $G^\vee$.
We have the 
tensor product action of $\on{Rep}(G^\vee)$  on
$\on{Rep}(\check K_i)$ via  the restriction functor along the inclusion $K^\vee_i\to G^\vee$.
On the other hand,
we have the Hecke action 
\[\on{Hk}_\theta:\on{Rep}(G^\vee)\otimes D(L^+G\backslash L^\theta X)\to D(L^+G\backslash L^\theta X),\ \ \ \ \ \ V\star\calF=f_!(\IC_V\tilde\boxtimes\calF)\]
where $f: \Gr\tilde\times L^\theta X=LG\times^{L^+G} L^\theta X\to  L^\theta X, [g,\gamma]\to g\gamma\theta(g)^{-1}$
is the action map and $\IC_V\tilde\boxtimes\calF$ is the twisted product of $\IC_V$ and $\calF$.

Note that 
a dimension theory $\delta$ on $L^\theta X$
induces a dimension theory $\tilde\delta$
on the twisted product $\Gr\tilde\times L^\theta X$ 
characterized by the property that,
for any $L^+G$-stable 
equidimensional
placid schemes
$S\subset\Gr$ 
and $Y\subset L^\theta X$, 
the dimension function 
$\tilde\delta_{S\tilde\times Y}:
S\tilde\times Y\to\mathbb Z$ 
on the 
 twisted product 
$S\tilde\times Y\subset \Gr\tilde\times L^\theta X$
is  constant  with value 
$\dim(S)+\delta(Y)$.
A dimension theory $\delta$ is called 
 Hecke compatible if 
 \[\tilde\delta=f^*\delta+\dim_f\]
 where $\dim_f$ is the relative dimension of $f$
 (see \cite[Section A.4]{CY1}).

\begin{thm}\cite{CY5}\label{ABSat}
Let $\delta$ be a Hecke compatible dimension theory on $L^\theta X$.
Then the Hecke action of $\on{Rep}(G^\vee)$
on $D(L^+G\backslash L^\theta X)$ is $t$-exact   
and induces a $\on{Rep}(G^\vee)$-action 
\[\on{Rep}(G^\vee)\otimes\on{Perv}_\delta (L^+G\backslash L^\theta X)\to \on{Perv}_\delta (L^+G\backslash L^\theta X)\]
Moreover,
the equivalence in Theorem \ref{ab RL}
is
compatible with the $\on{Rep}(G^\vee)$-actions.
    
\end{thm}

\begin{example}\label{example GL_2 abelian}
Consider the case $G=\GL_2$ with the nontrivial distinguished
involution $\theta_0(g)=J(g^{t})^{-1}J^{-1}$, where
$J=J_2$ is as in Example~\ref{GL Sp}; see also Example~\ref{example GL_n dual}(3).
Then $G^\vee=\GL_2$ and $\theta^\vee=\on{Ad}_s$, where
$s=s_2=\on{diag}(-1,1)$.  The three components of $X^\vee$ in~\eqref{components} have
stabilizers $T^\vee$, $\GL^+_2=\GL_2$, and $\GL^-_2=\GL_2$, where $T^\vee$ is the
diagonal torus.
According to \cite[6.2.2.]{CY3},
 the list of spherical orbits, orbit
representatives, 
and the reductive quotients of the $G(\mathcal O)$-stabilizers are given by:
\begin{itemize}
    \item 
    $\mathcal O_{2m}$, 
    $x_{2m}=\begin{pmatrix}
   t^{2m}& 0 \\
    0 & t^{2m}
\end{pmatrix}$, and $\SL_2$.
\item 
   $\calO_{a,a}$,  
    $x_{a,a}=\begin{pmatrix}
t^{2a+1}& 0 \\
   0 & -t^{2a+1}
\end{pmatrix}$, and $\on{O}_2$.

\item
 $\mathcal O_{a,b}$, $a>b$, 
    $x_{a,b}=\begin{pmatrix}
0& -t^{2a+1} \\
 t^{2b+1}   & 0
\end{pmatrix}$, and $\mu_2\times\mu_2$.
\end{itemize}
The orbits 
$\calO_{2m},\calO_{a,a}$ are closed and the closure
of $\calO_{a,b}$ is given by 
\[\overline\calO_{a,b}=\begin{cases}
    \bigsqcup_{0\leq i\leq \frac{a-b}{2}}\calO_{a-i,b+i},\ \ \ a-b\in 2\mathbb Z\\
    (\bigsqcup_{0\leq i\leq \frac{a-b-1}{2}}\calO_{a-i,b+i})\cup\calO_{a+b+1},\ \ \ a-b\in 2\mathbb Z+1
\end{cases}\]
We have 
$\on{codim}_{\overline\calO_{a+1,a-1}}(\calO_{a,a})=\on{codim}_{\overline\calO_{m,m-1}}(\calO_{2m})=2$
and 
the assignment
\[\delta(\calO_{2m})=0\ \ \ \delta(\calO_{a,a})=1\ \ \ \delta(\calO_{a,b})=a-b+1\]
defines a Hecke compatible dimension theory on 
$L^\theta X$.

Let $\sgn$ be the 
local system on $\calO_{a,a}$ corresponding to the
sign character of $\pi_0(\on{O}_2)\cong\mu_2$.
For $a>b$, 
let
$\mathcal L_{ij}$ 
be the local system on $\mathcal O_{a,b}$
corresponding to the character 
$\chi_{ij}(\epsilon_1,\epsilon_2)=\epsilon_1^i\epsilon_2^j$ 
$i,j\in\{0,1\}$ of $\mu_2\times\mu_2$.
The irreducible objects in  $\on{Perv}_{\delta}(L^+\GL_2\backslash L^\theta X)$
are given by 
$\IC(\calO_{2m},\mathbb C)$,
$\IC(\calO_{a,a},\mathbb C)$,
$\IC(\calO_{a,a},\sgn)$,
$\IC(\calO_{a,b},\calL_{i,j})$, $a>b$.
The irreducible representations of $\check T$ and $\GL^\pm_2$ are 
 the $T^\vee$-character $\chi_{p,q}(z_1,z_2)=z_1^pz_2^q$ and the $\GL_2^{\pm}$-representations
$
 V^\pm_{p,q}=\operatorname{Sym}^{p-q}(\mathbb C^2)\otimes{\det}^{\otimes q}
 \quad(p\geq q)$.
Analogous to the $\SL_2$ calculation in \cite[Sections~9.2--9.3]{CY4} we have the following explicit description of the bijection~\eqref{K-types}:
\begin{equation}\label{K-types bijection}
\begin{array}{c|c}
 \text{$\on{IC}$-complexes}&\text{$K$-types}\\ \hline
\IC(\calO_{2m},\mathbb C)&\chi_{m,m}\\
\IC(\calO_{a,a},\mathbb C)&\chi_{a+1,a}\\
\IC(\calO_{a,a},\sgn)&\chi_{a,a+1}\\
\IC(\calO_{a,b},\calL_{0,0})&\chi_{a+1,b}\\
\IC(\calO_{a,b},\calL_{1,1})&\chi_{b,a+1}\\
\IC(\calO_{a,b},\calL_{1,0})&V_{a,b+1}^+\\
\IC(\calO_{a,b},\calL_{0,1})&V_{a,b+1}^-.
\end{array}
\end{equation}
Finally, Theorem~\ref{ABSat} 
provides a lifting of the above bijection to  a $\on{Rep}(\GL_2)$-module equivalence
\[\on{Perv}_\delta(L^+\GL_2\backslash L^\theta X)
 \cong\on{Rep}(T^\vee)\oplus\on{Rep}(\GL_2^+)\oplus\on{Rep}(\GL_2^-).\]

\end{example}

\subsection{Relative derived Satake equivalence
and minimal $K$-types}

Let $T^*X^\vee$ be the cotangent bundle of the dual 
symmetric variety $X^\vee$ 
and let $T^*X^\vee/G^\vee$ be the quotient stack
with moment map $\mu:T^*X^\vee/G^\vee\to(\fg^\vee)^*/G^\vee$.
Note that 
\begin{equation}\label{decomp of T^*X}
    T^*X^\vee/G^\vee=\bigsqcup_{i\in I} T^*X_i^\vee/G^\vee=\bigsqcup_{i\in I}(\fp^\vee_i)^*/K^\vee_i
\end{equation}
where $\fg^\vee=\fk^\vee_i\oplus\fp^\vee_i$
is the Cartan decomposition of $\fg^\vee$ with respect to the involution 
$\theta^\vee_i$.
Let $\on{Perf}(T^*X^\vee[2]/G^\vee)$ 
and  $\on{Perf}((\fp^\vee_i)^*[2]/K^\vee_i)$)
be the $\mathbb C$-linear  dg derived category of 
$G^\vee$-equivariant 
perfect 
complexes on  $T^*X^\vee$ and $K^\vee_i$-equivariant 
perfect 
complexes on  $(\fp^\vee_i)^*$,
with the shearing indicated by $[2]$.
We have 
\[\on{Perf}(T^*X^\vee[2]/G^\vee)\cong\bigoplus_{i\in I} \on{Perf}((\fp^\vee_i)^*[2]/K^\vee_i)\]
Recall the derived Satake equivalence 
\[\Psi:D_c(L^+G\backslash LG/L^+G)\is\on{Perf}_{}((\fg^\vee)^*[2]/G^\vee)\]
in \cite{BF} that provides a Langlands dual description of the entire derived Satake category $D_c(L^+G\backslash LG/L^+G)$ of $G$.
We have the convolution action of $D_c(L^+G\backslash LG/L^+G)$ on $D_c(L^+G\backslash L^\theta X)$
and the tensor product action of $\on{Perf}_{}((\fg^\vee)^*[2]/G^\vee)$ on $\on{Perf}(T^*X^\vee[2]/G^\vee)$ via the pull-back along the moment map.

%\begin{example}\label{example of dual} Let $G=\on{SL_2}$ with any  involution $\theta$.
%Then \[T^*X^\vee/G^\vee\is T^*(\on{PGL}_2/\on{O}_2)/\on{PGL}_2\sqcup T^*(\on{PGL}_2/\on{PGL}_2)/\on{PGL}_2
%\is(\fp^\vee)^*/\on{O_2}\sqcup \on{pt}/\on{PGL}_2\] 
%\end{example}

We propose the following 
relative derived Satake equivalence for loop symmetric spaces:
\begin{conjecture}\label{relative derived}
There is an equivalence 
\begin{equation}\label{RL}
    \Psi_\theta:D_c(L^+G\backslash L^\theta X)\is\on{Perf}_{}(T^*X^\vee[2]/G^\vee)\cong\bigoplus_{i\in I}\on{Perf}((\fp^\vee_i)^*[2]/K^\vee_i)
\end{equation}
compatible with the action of the derived Satake equivalence
\[\Psi:D_c(L^+G\backslash LG/L^+G)\is\on{Perf}_{}((\fg^\vee)^*[2]/G^\vee)\]
\end{conjecture}

\begin{example}\label{example GL_2}
Consider the case $G=\GL_2$ and $\theta_0$ as in
Example~\ref{example GL_2 abelian}.
The conjecture predicts
\[
\begin{split}
 D_c(L^+\GL_2\backslash L^\theta X)
 \cong{}&\on{Perf}((\fp^\vee)^*[2]/T^\vee)\oplus\on{Perf}(\on{pt}/\GL_2)
  \oplus\on{Perf}(\on{pt}/\GL_2),
\end{split}
\]
where the trace pairing identifies $(\fp^\vee)^*$ with the
off-diagonal matrices
$\left(\begin{smallmatrix}0&b\\c&0\end{smallmatrix}\right)$
and $T^\vee$ acts by conjugation.
\end{example}

\subsection{Loop rotation equivariant}\label{double loop rotation}
Recall 
 the loop rotation-equivariant derived
Satake equivalence in \cite{BF}.
Let $\mathcal D_{G^\vee,\hbar}$ be the $\mathbb C[\hbar]$-algebra of asymptotic differential operators on 
$G^\vee$, where $\on{deg}(\hbar)=2$.
The dual group $G^\vee\times G^\vee$ acts naturally on $\mathcal D_{G^\vee,\hbar}$ 
and we denote by 
$\on{Perf}(\mathcal D_{G^\vee,\hbar}/G^\vee\times G^\vee)^{\text{weak}}$ the dg category of $G^\vee\times G^\vee$-weakly equivariant 
perfect dg-modules over $\mathcal D_{G^\vee,\hbar}$.
We have 
\[\on{Perf}(\mathcal D_{G^\vee,\hbar}/G^\vee\times G^\vee)^{\text{weak}}\cong\on{Perf}(U_\hbar(\fg^\vee)\otimes _{\mathbb C[\hbar]}U_\hbar(\fg^\vee),G^\vee)\]
where $\on{Perf}(U_\hbar(\fg^\vee)\otimes _{\mathbb C[\hbar]}U_\hbar(\fg^\vee),G^\vee)$
is the category of ``asymptotic Harish-Chandra bimodules'', that is, the 
dg category of 
perfect dg-bimodules over the asymptotic enveloping $\mathbb C[\hbar]$-algebra $U_\hbar(\fg^\vee)$
of $\fg^\vee$
with a compatible $G^\vee$-action satisfying
$v\cdot m-m\cdot v=\hbar\,d\rho(v)m$ for $v\in\fg^\vee$.
The double loop rotation version of \cite[Theorem 5]{BF} gives a monoidal equivalence
\[
\Psi_{\hbar}:D_c(L^+G\rtimes\widetilde{\mathbb G}_m\backslash LG/L^+G)
\cong\on{Perf}(\mathcal D_{G^\vee,\hbar}/G^\vee\times G^\vee)^{\text{weak}}
\cong\on{Perf}(U_\hbar(\fg^\vee)\otimes_{\mathbb C[\hbar]}
U_\hbar(\fg^\vee),G^\vee)
\]
where $\hbar$ is identified with the generator of 
$\on{H}^*_{\widetilde{\mathbb G}_m}(\on{pt})=\mathbb C[\hbar]$.

Let $\mathcal D_{X^\vee,\hbar}$ be the $\mathbb C[\hbar]$-algebra of asymptotic differential operators on 
$X^\vee$.
The dual group $G^\vee$ acts naturally on $\mathcal D_{\check X,\hbar}$ and we denote by 
$\on{Perf}(\mathcal D_{X^\vee,\hbar}/G^\vee)^{\text{weak}}$ the dg category of $G^\vee$-weakly equivariant 
perfect dg-modules over $\mathcal D_{X^\vee,\hbar}$,
where $\mathcal D_{X^\vee,\hbar}$ is viewed as dg-algebra with zero differential.
We have 
\[\on{Perf}(\mathcal D_{X^\vee,\hbar}/G^\vee)^{\text{weak}}\cong\bigoplus_{i\in I} \on{Perf}(U_\hbar(\fg^\vee),K^\vee_i)\]
where $\on{Perf}(U_\hbar(\fg^\vee)_{},K^\vee_i)$
is the category of ``asymptotic $(\fg^\vee,K^\vee_i)$-modules'', that is, the 
dg category of 
perfect dg-modules over the asymptotic enveloping $\mathbb C[\hbar]$-algebra $U_\hbar(\fg^\vee)$
of $\fg^\vee$
with a compatible $K^\vee_i$-action satisfying
$v\cdot m=\hbar\,d\rho(v)m$ for $v\in\fk^\vee_i$.

The category $D_c(L^+G\rtimes\widetilde{\mathbb G}_m\backslash LG/L^+G)$ acts by convolution
on $D_c(L^+G\rtimes\widetilde{\mathbb G}_m\backslash L^\theta X)$.
On the spectral side,
$\on{Perf}(U_\hbar(\fg^\vee)\otimes_{\mathbb C[\hbar]}U_\hbar(\fg^\vee),G^\vee)$
acts by tensor product on $\on{Perf}(U_\hbar(\fg^\vee),K^\vee_i)$.

\begin{conjecture}\label{TW}
There are equivalences
\[
\Psi_{\theta,\hbar}:D_c(L^+G\rtimes\widetilde{\mathbb G}_m\backslash L^\theta X)
\is\on{Perf}(\mathcal D_{X^\vee,\hbar}/G^\vee)^{\text{weak}}\cong\bigoplus_{i\in I}
\on{Perf}(U_\hbar(\fg^\vee),K^\vee_i)\]
compatible with the action of loop rotation derived Satake equivalence
\[
\Psi_{\hbar}:D_c(L^+G\rtimes\widetilde{\mathbb G}_m\backslash LG/L^+G)
\is\on{Perf}(\mathcal D_{G^\vee,\hbar}/G^\vee\times G^\vee)^{\text{weak}}\cong\on{Perf}(U_\hbar(\fg^\vee)\otimes_{\mathbb C[\hbar]}
U_\hbar(\fg^\vee),G^\vee)
.\]
\end{conjecture}

\begin{example}\label{example GL_2 h}
Continue with the $\GL_2$ involution of
Example~\ref{example GL_2 abelian}.
For double loop rotation, Conjecture~\ref{TW} predicts
\[
 D_c\bigl((L^+\GL_2\rtimes\widetilde{\mathbb G}_m)\backslash L^\theta X\bigr)
 \cong{}\on{Perf}(U_\hbar(\mathfrak{gl}_2),T^\vee)
 \oplus\on{Perf}(\mathbb C[\hbar],\GL_2)
  \oplus\on{Perf}(\mathbb C[\hbar],\GL_2).
\]
The last two terms are the compact blocks:
$\on{Perf}(U_\hbar(\mathfrak{gl}_2),\GL_2)
\cong\on{Perf}(\mathbb C[\hbar],\GL_2)$, where
$x\in\mathfrak{gl}_2$ acts as $\hbar\,d\rho(x)$.
\end{example}

\begin{remark}
    Conjectures \ref{relative derived} and \ref{TW} can be viewed as a generalization of the relative Langlands duality in \cite{BZSV} to the setting of (non-split) loop symmetric spaces. In \cite{D}, Dougal Davis independently formulated similar conjectures based on different considerations.
\end{remark}

\subsection{Extended Hecke actions}\label{ext Hecke}
Let $Z=Z(G)$ be the center of $G$.
Let $Z_{tor}$ and $Z^{\theta_0}$
be the subgroups of torsion elements and 
$\theta_0$-fixed points and 
let $Z^{\theta_0}_{tor}=Z^{\theta_0}\cap Z_{tor}$.
We fix a finite subgroup $A\subset Z^{\theta_0}_{tor}$ of order $n$.
Let $G_A=G/A$ be the quotient and let $G_A^\vee$
be its dual group. We have a natural short exact sequence 
\begin{equation}\label{dual central extension}
    1\ra A^\vee\to G^\vee_A\to G^\vee\to 1
\end{equation}
where $A^\vee=\on{Hom}(A,\mathbb G_m)$ is the Cartier dual of $A$.
Consider the action of  $G^\vee_A$ 
on $T^*X^\vee$ via the quotient map $G_A^\vee\to G^\vee$. Then the stack quotient 
$T^*X^\vee/ G^\vee_A$ is naturally a $B(A^\vee)$-gerbe over $T^*X^\vee/ G^\vee$
and it follows that the dg category 
$\on{Perf}(T^*X^\vee[2]/ G^\vee_A)$
of $G_A^\vee$-equivariant perfect complexes on $T^*X^\vee$, with the shearing indicated by $[2]$, decomposes as
\[\on{Perf}(T^*X^\vee[2]/ G^\vee_A)\cong\bigoplus_{a\in A}\on{Perf}(T^*X^\vee[2]/ G^\vee_A)_{a}\]
where $\on{Coh}(T^*X^\vee[2]/ G^\vee_A)_{a}$ is the subcategory of twisted complexes on $T^*X^\vee[2]/ G^\vee_A$
of weight $\chi_a:A^\vee\to\mathbb G_m$.
Here $\chi_a$ is the character associated to $a\in A\cong (A^\vee)^\vee$.

For any element $a\in Z^{\theta_0}_{tor}$,
we define the extended loop symmetric space associated to $a$ as
\[L_a^\theta X=\{\gamma\in G(F)|\gamma\theta(\gamma)= a
\}\]
and 
we set
\[L_A^\theta X=\bigsqcup_{a\in A} L_a^\theta X=\{\gamma\in G(F)|\gamma\theta(\gamma)\in A
\}.\]
The loop group $LG$ acts on $L_a^\theta X$
and $L^\theta_A X$ by the $\theta$-conjugation action 
$g\cdot\gamma=g\gamma\theta(g)^{-1}$.
We have 
\[D(L^+G\backslash L_A^\theta X)\cong\bigoplus_{a\in A} D(L^+G\backslash L_a^\theta X).\]
Note that 
if $a=g\theta_0(g)$ for some $g\in G$, then the map $\gamma\mapsto\gamma g^{-1}$
    induces an $LG$-equivariant isomorphism 
\begin{equation}\label{theta'}
        L^\theta_{a}X\cong L^{\theta'}X
        \end{equation}
    where $\theta'_0=\on{Ad}_g\circ\theta_0$.

We shall define an extended Hecke action 
on the $L^+G$ equivariant derived categories  $D(L^+G\backslash L^\theta_A X)$. To this end, 
consider the Weil restriction 
$L^{1/n}G=\on{Res}_{E/F}L(G\otimes E)$ and 
$L^{1/n}G_A=
\on{Res}_{E/F}L(G_A\otimes E)$
associated to the degree $n$
ramified extension $E=\mathbb C((u))\supset F$
where $u^n=t$.
We have the Galois action of 
 $\on{Gal}(E/F)\cong\mu_n$
 on $L^{1/n}G$ (resp. $L^{1/n}G_A$) given by $\xi\cdot g(u)=g(\xi u)$,
 where $\xi=\exp(2\pi i/n)$, and  
 $LG=(L^{1/n}G)^{\mu_n}$ (resp. $LG_A=(L^{1/n}G_A)^{\mu_n}$) are the fixed-point subgroups.
Consider the fiber product
\[\tilde LG_A=L^{1/n}G\times_{L^{1/n}G_A}LG_A\]
Then the projection to $L^{1/n}G$ induces 
\[\tilde LG_A\cong \{g\in L^{1/n}G|g^{-1}(\xi\cdot g)\in A\}\subset L^{1/n}G.\]

\begin{lemma}\label{extension}
  (1)  We have a short exact sequence 
    \[1\to A\to \tilde LG_A\stackrel{\on{pr}}\to LG_A\to 1\]
    of \'etale sheaves,
    where $pr$ is the natural projection map.
   
    (2) We have a short exact sequence 
   
       \[1\to LG\to \tilde LG_A\stackrel{c}\to A\to 1\]
        of \'etale sheaves,
       where $c(g)=g^{-1}(\xi\cdot g)\in A$.

      (3) The projection
      $\tilde LG_A\stackrel{pr}\to LG_A$ induces an isomorphism
      \[ \tilde LG_A/ L^+G\cong  LG_A/ L^+G_A.\]
      
\end{lemma}
\begin{proof}
    (1) For any  strictly Henselian local  $\mathbb C$-algebra $R$, we have the
    following diagram
  \[\xymatrix{1\ar[r]&A(R)\ar[r]\ar[d]&\tilde LG_A(R)\ar[r]\ar[d]&LG_A(R)\ar[d]&\\
1\ar[r]^{pr} &A(R)\ar[r]& L^{1/n}G(R)\ar[r]&L^{1/n}G(R)\ar[r]&H^1_{et}(R((u)),A)}\]
where the horizontal lines are exact and the vertical arrows are natural embeddings.
Note that the composed map 
$LG_A(R)\to LG^{1/n}(R)\to H^1_{et}(R((u)),A)$ factors through the 
inflation map 
$H^1_{et}(R((t)),A)\cong H^1_{et}(R((u)),A)\stackrel{\times n}\to H^1_{et}(R((u)),A)$, which is the zero map since $A$ has order $n$. It follows that $\pr$ is surjective. Part (1) follows.

  (2) For any $a\in A(\mathbb C)$, we can choose $n_1,...,n_r\in\mathbb Z$ such that 
  $a=(\xi^{n_1},...,\xi^{n_r})\in A(\mathbb C)\subset T(\mathbb C)\cong (\mathbb C^{\times})^r$.
  Then $g_a(u)=(u^{n_1},...,u^{n_r})\in T(E)\subset G(E)=L^{1/n}G(\mathbb C)$
  satisfying $\xi\cdot g_a(u)=g_a(\xi u)=a g_a(u)$ and $c(g_a)=a$. This implies that 
  $c(\mathbb C):\tilde LG_A(\mathbb C)\to A(\mathbb C)$ is surjective.
 For a general strictly Henselian local  $\mathbb C$-algebra $R$ with connected $\on{Spec}(R)$, we observe that 
 $A(R)=A(\mathbb C)$ and the above construction shows that $c(R):\tilde LG_A(R)\to A(R)$ is surjective. Part (2) follows.  

 (3) This follows from (1) and (2).

\end{proof}

Fix a square root $\xi^{1/2}$ of $\xi$ satisfying $(\xi^{1/2})^n=-1$ and consider the automorphism
$\theta_A:\tilde LG_A\to \tilde LG_A$
\[\theta_A(g)(u)=\theta_0(g(\xi^{1/2}u)).\]
Note that we have 
$\theta_A(\gamma)=\theta(\gamma)$ if $\gamma(t=u^n)=g(u)\in LG\subset \tilde LG_A$.

\begin{lemma}\label{theta_A}
    (1) We have $\theta_A^2(g)(u)=c(g)g(u)$
    for any $g(u)\in\tilde LG_A\subset L^{1/n}G$.

    (2) For any $\gamma\in L_a^\theta X$
    and $g\in \tilde L G_A$, we have $g\gamma\theta_A(g)^{-1}\in L_{ac(g)^{-1}}^\theta X$.
\end{lemma}
\begin{proof}
    Both (1) and (2) are direct computations.
\end{proof}

Consider the $\theta_A$-conjugation map
\[m_A:\tilde LG_A\times^{L^+G} L^\theta_AX\to L^\theta_AX,\ \ m_A(g,\gamma)=g\gamma\theta_A(g)^{-1} \]
Note that the restriction of $m_A$
to $LG\times^{L^+G} L^\theta_AX\subset \tilde LG_A\times^{L^+G} L^\theta_AX$ is the original $\theta$-conjugation action.
Then we get a monoidal action of 
 the $L^+G$-equivariant derived category $D_c(L^+G\backslash\tilde LG_A/L^+G)$ on $D_c(L^+G\backslash L_A^\theta X)$:
 \[\calF*\calM=(m_A)_!(\calF\tilde\boxtimes\calM)\]
 that extends the monoidal action of the derived Satake category $D_c(L^+G\backslash LG/L^+G)$.
 On the other hand, Lemma \ref{extension} (3) implies that 
 the pullback along the natural map
 \[L^+G\backslash \tilde LG_A/L^+G\to L^+G_A\backslash LG_A/L^+G_A\]
 induces a monoidal equivalence 
 \begin{equation}\label{ext Sat}
     \on{Perv}(L^+G\backslash \tilde LG_A/L^+G)\cong \on{Perv}(L^+G_A\backslash LG_A/L^+G_A)\cong\on{Rep}(G^\vee_A)
 \end{equation}
Thus by restricting the above monoidal action to $\on{Perv}(L^+G\backslash \tilde LG_A/L^+G)$, we obtain an action 
\begin{equation}\label{ext action map}
\on{Hk}_{\theta,A}:
\on{Rep}(G^\vee_A)\otimes D_c(L^+G\backslash L_A^\theta X)\to D_c(L^+G\backslash L_A^\theta X)
\end{equation}
of 
$\on{Rep}(G^\vee_A)$ on $D_c(L^+G\backslash L_A^\theta X)$ that extends the 
Hecke action of the abelian Satake category $\on{Perv}(L^+G\backslash LG/L^+G)\cong \on{Rep}(G^\vee)$.

Recall the conjectural relative derived Satake equivalence  \[\Psi_\theta^{-1}:\on{Perf}(T^*X^\vee[2]/G^\vee)\cong D_c(L^+G\backslash L^\theta X)\subset D_c(L^+G\backslash L^\theta_A X)\]
in~\eqref{RL}.
The functor  
    \[\on{Rep}(G^\vee_A)\times\on{Perf}(T^*X^\vee[2]/G^\vee)\to D(L^+G\backslash L_A^\theta X),\ \ (W,\calF)\to W*\Psi^{-1}_{\theta}(\calF)\]
    factors through the tensor product
    \[\on{Rep}(G_A^\vee)\otimes_{\on{Rep}(G^\vee)}\on{Perf}(T^*X^\vee[2]/G^\vee)\cong\on{Perf}(T^*X^\vee[2]/G^\vee_A)\]
    and gives rise to a functor
\begin{equation}\label{extended functor}
    \on{Perf}(T^*X^\vee[2]/G^\vee_A)\to D(L^+G\backslash L_A^\theta X)
\end{equation}
compatible with the $\on{Rep}(G^\vee)$
Hecke action. 

\begin{conjecture}\label{extended}
The functor~\eqref{extended functor} is fully faithful and induces an equivalence
    \[\Psi_{\theta,A}:D_c(L^+G\backslash L_A^\theta X)\cong\on{Perf}(T^*X^\vee[2]/G^\vee_A).\]
 Moreover, for any $a\in A$, it restricts to an 
equivalence of categories
\[\Psi_{\theta,a}:D_c(L^+G\backslash L_{a^{-1}}^\theta X)\cong\on{Perf}(T^*X^\vee[2]/G^\vee_A))_a.\]
\end{conjecture}

It is known that any involution $\theta'_0$
in the inner class of a distinguished involution $\theta_0$ is of the 
form $\theta_0'=\on{Ad}_g\circ\theta_0$
for some $g\in G$ satisfying $a=g\theta_0(g)\in Z^{\theta_0}_{tor}$.
Thus Conjecture \ref{extended}
extends the relative derived Satake equivalence in Conjecture~\ref{relative derived} to
all involutions in the inner class of $\theta_0$ (not just those which are in the pure inner class of $\theta_0$).

\begin{example}
    Consider the case $G=\SL_2$, $A=Z(\SL_2)=\mu_2$, and $G^\vee_A=\SL_2$.
    We have 
$-1=g\theta_0(g)=g^2$ where $g=\on{diag}(i,-i)$. 
Thus  $\theta_0'=\on{Ad}_g$ is the split involution of $\SL_2$ and 
we have $L_{-1}^\theta X(\mathbb C)\cong L^{\theta'}X(\mathbb C)\cong \SL_2(F)/\on{SU}_2(F')$.
The conjectures above say that there are equivalences
\[D_c(L^+\on{SL}_2\backslash L^{\theta}_{-1} X)\cong \on{Perf}_{}(T^*(\on{PGL}_2/\on{PO_2})[2]/\on{SL_2})_{-1}\oplus\on{Perf}_{}(\on{pt}/\on{SL_2})_{-1}\]
    
\end{example}

On the other hand,
if the center of $G$ is connected then the extended
Conjecture \ref{extended}
follows from Conjecture~\ref{relative derived}:

\begin{lemma}\label{connected center local}
Assume $Z(G)$ is connected.  

(1)
Every $\chi_a:A^\vee\to\mathbb G_m$
extends to a character $\tilde\chi_a:G_A^\vee\to\mathbb G_m$.
Fix such extensions. Furthermore,
tensoring with $\tilde\chi_a$ preserves coherent and perfect
complexes on $T^*X^\vee[2]/G_A^\vee$ and  sends twisted complexes of weight $a'$ to
weight $a'a$. 

(2)  The autoequivalence
$\on{Hk}_{\theta,A}(\tilde\chi_a,-)$ is
$\on{Rep}(G^\vee)$-Hecke equivariant, restricts to
\begin{equation}\label{local sector shift}
 \on{Hk}_{\theta,A}(\tilde\chi_a,-):D_c(L^+G\backslash L^\theta_{a'}X)
 \xrightarrow{\sim}
 D_c(L^+G\backslash L^\theta_{a'a^{-1}}X),
\end{equation}
and satisfies
\[
 \Psi_{\theta,A}(\calM\otimes\tilde\chi_a)
 \cong
 \on{Hk}_{\theta,A}(\tilde\chi_a,\Psi_{\theta,A}(\calM)).
\]

(3) Conjecture~\ref{relative derived} implies
Conjecture~\ref{extended}.
\end{lemma}
\begin{proof}

(1).
The isogeny $Z\to Z_A=Z/A$
gives rise to an exact sequence
\[X_*(Z)\to X_*(Z_A)\to X^*(A^\vee)\to 1\]
 so $\chi_a\in X^*(A^\vee)$ lifts to a
central cocharacter $\lambda\in X_*(Z_A)$ of $G_A$, equivalently a character
$\tilde\chi_a$ of $G_A^\vee$. 
The second claim follows from the definition.

(2) and (3).
Let $\mu\in X_*(Z)$ be a lifting of  $n\lambda\in\on{Ker}(X_*(Z_A)\to X^*(A^\vee))$. Then
$\mu(u)\in Z(E)\subset G(E)$ satisfies $c(\mu(u))=\mu(\xi)=a$, that is, $\mu(u)\in\tilde LG_A(\mathbb C)$. Moreover,
under the extended Satake equivalence~\eqref{ext Sat}, the character 
$\tilde\chi_a$ maps to the irreducible $\IC$-complex 
supported at the point $[\mu(u)]$ in $\tilde LG_A/L^+G$.
By Lemma~\ref{theta_A}, the extended Hecke 
action
 is given by the  graph of $\gamma\mapsto r\gamma$, where
$r(t)=\mu(u)\theta_A(\mu(u))^{-1}\in Z(F)$ and $r\theta(r)=a^{-1}$.
Part (2) follows.
Part (3) follows from part (2) with $a'=e$.

\end{proof}

\begin{example}\label{GL central Hecke}
For the $\on{Sp}_{2m}=(\GL_{2m})^{\theta_0}$ and $\on{O}_{2m}=(\GL_{2m})^{\theta_0'}$ in
Example~\ref{GL Sp}, take $A=\{\pm I_{2m}\}$ and $a=a^{-1}=-I_{2m}$.
Then we have 
\[
 G_A^\vee\cong
 \{(M,z)\in\GL_{2m}\times\mathbb G_m:\det M=z^2\}
\]
with natural embedding 
$A\cong A^\vee\subset G^\vee_A$ sending  $\pm I_{2m}\to (I_{2m},\pm1)$ and projection $G^\vee_A\to G^\vee=\GL_{2m}, (M,z)\to M$.
The character $\chi_a:A\to\mu_2, \chi_a(-I_{2m})=-1$  admits an extension
to a character $\tilde\chi_a(M,z)=z$.
We have 
$\lambda=\frac{1}{2}(1,...,1)\in X_*(Z(\GL_{2m})/\pm I_{2m})\cong\frac{1}{2}\mathbb Z$, $\mu=(1,...,1)\in X_*(Z(\GL_{2m}))\cong\mathbb Z$.
For the representative $\mu(u)=uI_{2m}$, we have
\[
r(t)=\mu(u)\theta_A(\mu(u))^{-1}
=\xi^{1/2}tI_{2m}\in Z(F),
\]
with $r\theta(r)=-I_{2m}=a^{-1}$. Using the isomorphism
$L^\theta_a X\cong L^{\theta'} X$
in~\eqref{theta'}, the equivalence~\eqref{local sector shift} when $a'=e$
is given by 
\[\on{Hk}_{\theta,A}(\tilde\chi_a,-)
 \cong(\tau_\mu)_!: D_c(L^+G\backslash L^\theta X)
 \cong D_c(L^+G\backslash L^{\theta'} X)
\]
where
\[
 \tau_\mu:L^\theta X\cong L^\theta_{a^{-1}} X\cong L^{\theta'}X,\qquad
 \gamma(t)\to\xi^{1/2}t\gamma(t)\to\xi^{1/2}t\gamma(t)J_{2m}.
\]
This identification differs from the isomorphism $\tau$ in Example~\ref{GL Sp} by the central translation $\delta(t)\mapsto\xi^{1/2}\delta(t)$ on the target.
\end{example}

\section{Geometric Langlands on the twistor $\bbP^1$}\label{GLT}

\subsection{Real reductive groups}
From the classification of real reductive groups, for each involution $\theta_0$ of $G$, there exists 
a complex conjugation, that is, an anti-holomorphic involution, $\eta_{0,c}$ of $G$ such that 
$G_c=G^{\eta_{0,c}}$ is a compact real form of $G$
and $\theta_0\circ\eta_{0,c}=\eta_{0,c}\circ\theta_0$. 
Moreover, the assignment sending $\theta_0$ to $\eta_0:=\theta_0\circ\eta_{0,c}$
defines a bijection between the isomorphism classes of involutions and complex conjugations of $G$, known as the Cartan bijection.

The fixed points $K=G^{\theta_0}$ is a symmetric subgroup of $G$ and 
the intersection
$K_c=K\cap G_c$ is a maximal compact subgroup of the real form $G_\mathbb R=G^{\eta_0}$, with complexification $K$.
We can organize the above Lie groups into the following diagram
\beq\label{eq:diamond}
\xymatrix{&G&\\
K\ar[ru]\ar[ru]&G_\mathbb R\ar[u]&G_c\ar[lu]\\
&K_c\ar[lu]\ar[u]\ar[ru]&}
\eeq
A conjugation $\eta_0$
or the associated real form $G_\bbR$
is called quasi-split 
(resp. quasi-compact)
if 
the corresponding involution $\theta_0$  is 
quasi-split
(resp. distinguished).
Note that $\eta_0$ is quasi-split if and only if there is an $\eta_0$-stable Borel subgroup $B=\eta_0(B)$
in $G$.

We say
two conjugations $\eta_0$ and $\eta_0'$
are in the same $G$-conjugacy class if $\eta_0'=\on{Ad}_g\circ\eta_0\circ\on{Ad}_{g^{-1}}$ for some $g\in G$.
We say
two conjugations $\eta_0$ and $\eta_0'$
are in the same inner class if
$\eta_0'=\on{Ad}_g\circ\eta_0$ for some $g\in G$.
We say
two conjugations $\eta_0$ and $\eta_0'$
are in the same pure inner class if
$\eta_0'=\on{Ad}_g\circ\eta_0$
for some $g\in G$ satisfying $g\eta_0(g)=e$.

It is known that 
each inner class of conjugations contains a unique $G$-conjugacy class of quasi-split conjugations, and a  unique $G$-conjugacy class of quasi-compact conjugations.

Set 
$Z_{tor}^{\theta_0}=Z^{\theta_0}\cap Z_{tor}$
and $Z_{tor}^{\eta_0}=Z^{\eta_0}\cap Z_{tor}$. 
According to \cite[Lemma 8.7]{AT}, we have $Z_{tor}^{\theta_0}=Z_{tor}^{\eta_0}$.

\begin{example}\label{GL_n}
    Consider the case $G=\GL_{n}$.
    Then there are two inner classes 
    of conjugations on $\GL_{n}(\bbC)$, 
    the inner class of compact conjugation
    $\eta_{0,c}(g)=(\bar g^{t})^{-1}$
    with the compact real form $\on{U}(n)$ the unitary group
    and the inner class of split
    conjugation $\sigma_{0}(g)=\bar g$ with split real form 
    $\GL_n(\bbR)$.
    Representatives of the real forms in each inner class are given by 
    $\{\on{U}(p,q)|p\leq q,p+q=n\}$
    with conjugations given by 
    $\eta_{0,p,q}=\on{Ad}_{\on{diag}(I_p,-I_q)}\circ\eta_{0,c}$
    and $\{\GL_n(\mathbb R),\on{GL}_{n/2}(\mathbb H)\ (\text{exists only when $n$ is even})\}$ where the conjugation for $\on{GL}_{n/2}(\mathbb H)$ is given by 
    $\on{Ad}_{J_n}\circ\sigma_0$.
    Note that
$\{\on{U}(p,q)|p\leq q,p+q=n\}$ are in the same pure inner class, but when $n$ is even, $\GL_n(\bbR)$ and $\GL_{n/2}(\mathbb H)$ are in different pure inner classes.
\end{example}

\subsection{Bundles on twistor $\mathbb P^1$}\label{twistor bundles}
Let $\bbP^1$ be the complex projective line.
The Galois group $\on{Gal}(\bbC/\bbR)$ of $\bbR$
acts on $\bbP^1$ via the 
antipodal conjugation 
$c:\mathbb P^1\to\mathbb P^1$ sending $c(z)=-\bar z^{-1}$,
 and we denote by 
$\widetilde{\mathbb P}^1_\bbR=\mathbb P^1/\on{Gal}(\bbC/\bbR)$ 
the Galois-descent known as the
twistor $\mathbb P^1$.
We write $[0]=[\infty]\in\widetilde{\mathbb P}^1_\bbR$
for the orbit of $\{0,c(0)=\infty\}$.

Let $\Bun_{G}(\bbP^1)$ be the stack of $G$-bundles on $\bbP^1$.
The conjugation $\eta_0$ on $G$ and $c$ on $\bbP^1$ induce a conjugation 
$\eta:\Bun_{G}(\bbP^1)\to \Bun_{G}(\bbP^1)$.
We denote by
\[\Bun_{G}(\bbP^1)_{\eta}\] the real analytic stack of real points of $\Bun_G(\bbP^1)$, to be 
called the stack of 
 $G$-bundles
on the twistor $\bbP^1$.
It classifies a $G$-bundle $\mE$ on $\bbP^1$
together with an isomorphism $\iota:\mE\is \eta(\mE)$
such that the composition
\[\on{id}:\mE\stackrel{\iota}\longrightarrow \eta(\mE)\stackrel{\eta(\iota)}\longrightarrow \eta(\eta(\mE))\]
is the identity map. 
Equivalently, we can view $\iota$
as a  $\eta_0$-semilinear lift 
\[\xymatrix{\calE\ar[r]^{\iota}_{}\ar[d]&\calE\ar[d]\\
\mathbb P^1\ar[r]^c&\mathbb P^1}\]
of the antipodal conjugation $c:\mathbb P^1\to\mathbb P^1$
with $\iota^2=\on{id}$.
We will also use the notation 
\[\Bun_{G_\bbR}(\widetilde{\mathbb P}^1_\bbR)\]
for $\Bun_{G}(\bbP^1)_\eta$
to emphasize the real group $G_\bbR$.

\begin{example}\label{GL_2(R)}
Consider the split  real form 
$\GL_2(\bbR)$ of $\GL_2$ 
in 
Example~\ref{GL_n}.
Following  
\cite[6.1.2]{CY3},
here is the list of $\mathbb R$-points $(\mathcal E,\iota)\in\Bun_{\GL_2(\bbR)}(\widetilde{\mathbb P}^1_\bbR))$
and the reductive quotients 
$\on{Aut}(\mathcal E)_{red}$
of their automorphism groups:
\begin{itemize}
    \item 
    
      $\mathcal E=\mathcal O(2m+1)\oplus\mathcal O(2m+1)$, $\iota=\begin{pmatrix}
   0& 1 \\
    -1 & 0
\end{pmatrix}$, and $\on{Aut}(\mathcal E)_{red}=\GL_1(\mathbb H)$.
  
\item 

      $\mathcal E=\mathcal O(2a)\oplus\mathcal O(2a)$, $\iota=\begin{pmatrix}
   1& 0 \\
    0 & 1
\end{pmatrix}$, and  $\on{Aut}(\mathcal E)_{red}\simeq\GL_2(\mathbb R)$.

\item 

    $\mathcal E=\mathcal O(2a)\oplus\mathcal O(2b)$, $a> b$, $\iota=\begin{pmatrix}
   1& 0 \\
    0 & 1
\end{pmatrix}$, and  $\on{Aut}(\mathcal E)_{red}=\mathbb R^\times\times\mathbb R^\times$.
\end{itemize}

\end{example}

We have the following useful fact:
\begin{lemma}\label{pure inner, inner}
(1) $\Bun_{G}(\bbP^1)_{\eta}$ only depends on the pure inner class of $\eta_0$. That is, if $\eta_0'=\on{Ad}_g\circ\eta_0$ for some $g\in G$
satisfying $g\eta_0(g)=e$, then there is an isomorphism 
of real analytic stacks $\Bun_{G}(\bbP^1)_{\eta}\cong \Bun_{G}(\bbP^1)_{\eta'}$.
 
 (2)   Assume $Z(G)$ is connected.
 Then
 $\Bun_{G}(\bbP^1)_{\eta}$ only depends on the inner class of $\eta_0$. That is, if $\eta_0'=\on{Ad}_g\circ\eta_0$ for some $g\in G$, then there is an isomorphism 
of real analytic stacks $\Bun_{G}(\bbP^1)_{\eta}\cong \Bun_{G}(\bbP^1)_{\eta'}$.
\end{lemma}
\begin{proof}
At the level of isomorphism classes,
Part (1) is \cite[Lemma 55]{CY3}
and Part (2) is \cite[Proposition 10.4]{K}.
One can upgrade the argument in \emph{loc. cit.} to the level of real analytic stack as follows.

Let $a=g\eta_0(g)\in Z(G)^{\eta_0}$.
If $\iota':\calE'\to\calE'$ is an $\eta'_0$-semilinear lift of the antipodal conjugation
with $(\iota')^2=1$, then 
$\iota:\calE\to\calE$, where $\calE=\calE'$ with
$\iota(e)=\iota'(e)g$ is
$\eta_0$-semilinear lift and
\[
\iota^2(e)=e\,\eta'_0(g)g=e\,g\eta_0(g)=ea.
\]
For $a=1$,
the assignment $(\calE',\iota')$ to $(\calE,\iota)$ provides the desried isomorphism in
(1).

For (2), regard $Z=Z(G)$ as a real torus under $\eta_0$.
Its decomposition into split, compact, and induced factors
(see \cite[Theorem 2]{Cas}) gives
\[
a=\lambda(-1)z\eta_0(z)
\]
for a real cocharacter $\lambda:\mathbb G_m\to Z$ and $z\in Z$:
the norm is surjective on compact and induced factors and has
image $\mathbb R_{>0}$ on each split factor.
Replacing 
$g$ by $z^{-1}g$ in the 
definition of $\iota$ we get 
a $\eta_0$-semilinear lift with
$\iota^2=a=\lambda(-1)\on{Id}$.
Let $\omega^{1/2}=\calO(-1)$ be the tautological bundle on $\bbP^1$.
The quaternionic structure  $j:\bbC^2\to\bbC^2,
\ j(z_0,z_1)=(-\bar z_1,\bar z_0)$ provides a lifting of the antipodal conjugation to
an anti-holomorphic isomorphism
$j_{\omega^{1/2}}:\omega^{1/2}\cong \omega^{1/2}$
satisfying $j^2=-1$.
Similarly, the dual bundle $\omega^{-1/2}=\calO(1)$ has the dual quaternionic structure $j_{\omega^{-1/2}}:\omega^{-1/2}\cong \omega^{-1/2}$ such that $j_{\omega^{1/2}}\otimes j_{\omega^{-1/2}}$
is the standard conjugation on $\calO\cong\omega^{1/2}\otimes \omega^{-1/2}$.
Push forward the quaternionic line torsor $\mathcal O(1)^\times$
along $\lambda$. The resulting $Z$-torsor $(P_a,j_a)$ has
semilinear lift satisfying $j_a^2=a$.
Tensoring the preceding $(\mathcal E,\iota)$ with
$(P_a,j_a)^{-1}$ therefore provides the isomorphism in (2).

\end{proof}

\begin{example}\label{O(-1)}
The discussion in Example \ref{GL_n}
implies that for $G=\GL_n$,
we have \[\Bun_{\on{U}(n)}(\widetilde{\mathbb P}^1_\bbR)\cong \Bun_{\on{U}(p,q)} (\widetilde{\mathbb P}^1_\bbR),\ \ \ 
\Bun_{\GL_n(\mathbb R)}(\widetilde{\mathbb P}^1_\bbR)\cong \Bun_{\GL_{m}(\mathbb H)}(\widetilde{\mathbb P}^1_\bbR)\ \ \text{if\ \ }n=2m.\] 
The latter isomorphism admits the following explicit construction. 
A $\GL_n(\bbR)$-bundle on $\widetilde{\mathbb P}^1_\bbR$
can be described as a complex rank $n$ bundle $\calE$
on $\bbP^1$ together with a lifting of the antipodal 
conjugation $c:\bbP^1\cong\bbP^1$ to an 
anti-holomorphic isomorphism
$\iota:\calE_\bbR\cong\calE_\bbR$ satisfying 
$\iota^2=id$. Similarly,
a $\GL_m(\bbH)$-bundle on $\widetilde{\mathbb P}^1_\bbR$
can be described as a complex rank $2m$ bundle $\calE_{\bbH}$
on $\bbP^1$ together with an anti-holomorphic lifting 
$\iota_\bbH:\calE_{\bbH}\cong \calE_{\bbH}$ satisfying 
$\iota_\bbH^2=-id$.
Now
tensoring with $(\omega^{1/2},j_{\omega^{1/2}})$
gives rise to the desired isomorphism
\begin{equation}\label{tau}
    \Bun_{\GL_{2m}(\mathbb R)}(\widetilde{\mathbb P}^1_\bbR)\cong \Bun_{\GL_{m}(\mathbb H)}(\widetilde{\mathbb P}^1_\bbR),\ \ (\calE,\iota)\to (\calE_{\bbH}=\calE_{}\otimes\omega^{1/2},\iota_\bbH=\iota\otimes j_{\omega^{1/2}}).
\end{equation}
with inverse given by tensoring with 
$(\omega^{-1/2},j_{\omega^{-1/2}})$.

Assume $n=2$.
Following \cite[Section~6.2.2]{CY3},
here is the list of $\mathbb R$-points $(\mathcal E_\bbH 
,\iota_\bbH)\in\Bun_{\GL_1(\bbH)}(\widetilde{\mathbb P}^1_\bbR))$
and the reductive quotients 
$\on{Aut}(\mathcal E_\bbH)_{red}$
of their automorphism groups:
\begin{itemize}
    \item 
    
      $\mathcal E_\bbH=\mathcal O(2m)\oplus\mathcal O(2m)$, $\iota_\bbH=\begin{pmatrix}
   1& 0 \\
    0 & 1
\end{pmatrix}$, and $\on{Aut}(\mathcal E_\bbH)_{red}=\GL_1(\mathbb H)$.
  
\item 

      $\mathcal E_\bbH=\mathcal O(2a-1)\oplus\mathcal O(2a-1)$, $\iota_\bbH=\begin{pmatrix}
   1& 0 \\
    0 & -1
\end{pmatrix}$, and  $\on{Aut}(\mathcal E_\bbH)_{red}\simeq\GL_2(\mathbb R)$.

\item 

    $\mathcal E_\bbH=\mathcal O(2a-1)\oplus\mathcal O(2b-1)$, $a> b$, $\iota_\bbH=\begin{pmatrix}
   0& -1 \\
    1 & 0
\end{pmatrix}$, and  $\on{Aut}(\mathcal E_\bbH)_{red}=\mathbb R^\times\times\mathbb R^\times$.
\end{itemize}
Note that tensoring with $\omega^{1/2}=\calO(-1)$ sends the list in Example \ref{GL_2(R)}
to the above list.

\end{example}

\subsection{Betti local systems on the twistor $\bbP^1$}\label{Betti}
As explained  in \cite[Section 5.5]{Z1}, for any real form 
$G_\bbR$ of $G$, there is a 
geometric action $\on{act}^{\on{geo}}:\mu_2\is\on{Gal}(\bbC/\bbR)\to\on{Aut}(G^\vee)$
coming from geometric Satake equivalence.
Let $G^L=G^\vee\rtimes_{\on{act}^{\on{geo}}}\mu_2$ be the 
Langlands dual group associated to $G_\bbR$, where 
$\mu_2$ acts on $G^\vee$ via the 
$\on{act}^{\on{geo}}$.
We have a natural exact sequence
\[1\to G^\vee\to G^L\to\mu_2\to1\]
and let 
$G^L_{-1}$ be the preimage of the nontrivial element of $\mu_2$ along $G^L\to\mu_2$.
It follows from \cite[Lemma 5.5.5.]{Z1} 
and \cite[Remark 8.2]{AT}
that 
$\on{act}^{\on{geo}}(-1)=\theta^\vee$ and hence 
there is an isomorphism of 
short exact sequences
\[\xymatrix{1\ar[r]& G^\vee\ar[r]\ar[d]^\simeq&G^L\ar[r]\ar[d]^\simeq&\mu_2\ar[r]\ar[d]^\simeq&1\\
1\ar[r]& G^\vee\ar[r]&G^L_{\theta}\ar[r]&\mu_2\ar[r]&1}\]
where $G^L_\theta$ is the dual group of $X$ in~\eqref{dual group of X}.
In particular, we have an isomorphism 
$G^L_{-1}\is G^L_{\theta,-1}$.

Denote by
$\on{Loc}_{G^L}(\widetilde{\mathbb P}^1_\bbR)$ the derived Betti moduli of  
$G^L$-local system on $\widetilde{\mathbb P}^1_\bbR$ together with an isomorphism 
of the induced $\mu_2$-local system on $\widetilde{\mathbb P}^1_\bbR$ with the 
one given by the $\mu_2$-covering $\mathbb P^1\to\widetilde{\mathbb P}^1_\bbR$.
Using the gluing presentation 
\[\widetilde{\mathbb P}^1_\bbR\is\mathbb P^1/\mu_2\is  (\bG_m/\mu_2)\sqcup_{\bG_m}\bbA^1\]
we obtain  a presentation 
\beq\label{presentation}
\on{Loc}_{G^L}(\widetilde{\mathbb P}^1_\bbR)\is (G^L_{-1}\times^R_{G^\vee} \on{pt})/G^\vee
\eeq
as a derived fiber product,
where $G^L_{-1}\to G^\vee$ is the square map
and $\on{pt}\to G^\vee$ is the inclusion of identity.

Let $TX^\vee[-1]$ be the shifted tangent bundle of the dual symmetric space $X^\vee$. 
Consider the quotient stack $TX^\vee[-1]/G^\vee$
with respect to the natural $G^\vee$-action.

\begin{lemma}\label{shifted}
There is an isomorphism of derived stacks
\[\on{Loc}_{G^L}(\widetilde{\mathbb P}^1_\bbR)\is TX^\vee[-1]/G^\vee\]
\end{lemma}
\begin{proof}
By the presentation~\eqref{presentation} and~\eqref{ext loc},
it suffices to show that there is a $G^\vee$-equivariant isomorphism 
$TX^\vee[-1]\is G^L_{-1}\times^R_{G^\vee} \on{pt}$.
Note that the square map $G^L_{-1}\is G^L_{\theta,-1}=G^\vee\rtimes\{-1\}\to G^\vee$ is given by $(g,-1)\to (g,-1)^2=(g\theta^\vee(g),1)$. 
Thus $G^L_{-1}\times_{G^\vee} \on{pt}$
is isomorphic to the following derived fiber product
\[\xymatrix{G^L_{-1}\times^R_{G^\vee} \on{pt}\ar[r]\ar[d]&G^\vee\ar[d]^{\Delta}\\
G^\vee\ar[r]^{\id\times f}&G^\vee\times G^\vee}\]
where 
$f:G^\vee\to G^\vee,\ \ f(g)=\theta^\vee(g)^{-1}$.
Note that the underlying scheme of $G^L_{-1}\times^R_{G^\vee} \on{pt}$
is isomorphic to the dual symmetric variety $X^\vee=\{g\theta^\vee(g)=e\}$.
Since the map $f$ is an automorphism of 
$G^\vee$ of finite order, \cite[Theorem 4.4]{ACH} implies that $G^L_{-1}\times^R_{G^\vee} \on{pt}$
is isomorphic to the shifted tangent bundle
$G^L_{-1}\times^R_{G^\vee} \on{pt}\is TX^\vee[-1]$. Since all the morphisms involved are $G^\vee$-equivariant we see that 
the desired isomorphism is also $G^\vee$-equivariant.
The lemma follows.

\end{proof}

\subsection{Hecke and spectral actions}
Consider the stack of Hecke modifications
$\on{Hecke}_{\eta}$ classifying quadruples
$((\calE,\iota),(\calE',\iota'),x,\phi)$
where $(\calE,\iota),(\calE',\iota')\in\Bun_{G}(\bbP^1)_\eta$, $x\in\mathbb P^1$, and 
$\phi:\calE|_{\mathbb P^1\setminus \{x,c(x)\}}\cong\calE'|_{\mathbb P^1\setminus \{x,c(x)\}}$ such that \[\phi=(\iota')^{-1}\circ \eta(\phi)\circ\iota:\calE|_{\mathbb P^1\setminus \{x,c(x)\}}\cong c(\calE)|_{\mathbb P^1\setminus \{x,c(x)\}}\cong c(\calE')|_{\mathbb P^1\setminus \{x,c(x)\}}\cong\calE'|_{\mathbb P^1\setminus \{x,c(x)\}}.\]
We have natural projection maps
\beq\label{modification}
\Bun_{G}(\bbP^1)_\eta\stackrel{\overleftarrow{h}}\longleftarrow
\on{Hecke}_{\eta}\stackrel{\overrightarrow{h}\times\pi}\longrightarrow\Bun_{G}(\bbP^1)_\eta\times\mathbb P^1
\eeq
given by 
$\overleftarrow{h}(((\calE,\iota),(\calE',\iota'),x,\phi))=(\calE,\iota)$
and 
$(\overrightarrow{h}\times\pi)(((\calE,\iota),(\calE',\iota'),x,\phi))=((\calE',\iota'),x)$.
We also have the restriction map
\[r:\on{Hecke}_\eta\longrightarrow (L^+G\backslash LG/L^+G)/\on{Aut}(D),\ \ r_x((\calE,\iota),(\calE',\iota'),\phi)=\phi|_{D_x^\times\cong D^\times}\]
where 
$L^+G\backslash LG/L^+G$
is the 
Hecke stack, $\on{Aut}(D)$ is the automorphism group of the formal disc $D=\on{Spec}(\mathcal O)$,
and $D^\times_x\cong D^\times$ is an identification of the formal punctured disc around $x$ with $D^\times=D\setminus\{0\}$. 

Let $D(\Bun_{G}(\bbP^1)_\eta)$ be the dg category of $\bbC$-constructible complexes on $\Bun_{G}(\bbP^1)_\eta$.
The Hecke action of $\on{Rep}(G^\vee)$ is given by 
\[\on{Hk}_\eta:\on{Rep}(G^\vee)\otimes D(\Bun_{G}(\bbP^1)_\eta)\to D(\Bun_{G}(\bbP^1)_\eta\times\mathbb P^1)\]
\[\on{Hk}_\eta(V,\calF)=(\overrightarrow{h}\times\pi)_!(\overleftarrow{h}^*\calF\otimes r^*\on{IC}_V)\]
where $\on{IC}_V\in\on{Perv}(L^+G\backslash LG/L^+G)\cong\on{Rep}(G^\vee)$
is the image of $V$ under the abelian Satake equivalence.

We can also consider the Hecke modification
$\on{Hecke}_{\eta,x}=\pi^{-1}(x)$
at a point $x\in\mathbb P^1$ with natural projections
\[\Bun_{G}(\bbP^1)_\eta\stackrel{\overleftarrow{h_x}}\longleftarrow^{}\on{Hecke}_{\eta,x}\stackrel{\overrightarrow{h_x}}\longrightarrow^{}\Bun_{G}(\bbP^1)_\eta\]
and restriction map
\[r_x=r|_{\on{Hecke}_{\eta,x}}:\on{Hecke}_{\eta,x}\longrightarrow (L^+G\backslash LG/L^+G)/\on{Aut}(D).\]
The Hecke action at $x$ is given by
\[\on{Hk}_{\eta,x}:\on{Rep}(G^\vee)\otimes D(\Bun_{G}(\bbP^1)_\eta)\to D(\Bun_{G}(\bbP^1)_\eta)\]
\[\on{Hk}_{\eta,x}(V,\calF)=\overrightarrow{h_x}_!(\overleftarrow{h_x}^*\calF\otimes r_x^*\on{IC}_V).\]

\begin{lemma}\label{locally constancy}
    The Hecke action of $\on{Rep}(G^\vee)$
    on $D(\Bun_{G}(\bbP^1)_\eta)$ is locally constant 
    in $x\in\mathbb P^1$. That is,  a path $\gamma$ from $x$ to $x'$ gives rise to an isomorphism 
    of functors $\gamma:\on{Hk}_x\cong\on{Hk}_{x'}$.
    Moreover, these isomorphisms
    depend homotopy coherently on the path.
\end{lemma}
\begin{proof}
    It is known that the cotangent bundle of 
$\Bun_{G}(\mathbb P^1)$ consists of only nilpotent Higgs fields.
Thus the same is true for its real form
$\Bun_{G}(\bbP^1)_\eta$
and the same argument as in \cite[Theorem 1.2.1]{NY}
implies the lemma.
\end{proof}

We shall show that the  Hecke actions  factor through a
spectral action of $\on{Perf}(\on{Loc}_{G^L}(\widetilde{\mathbb P}^1_\bbR))$.
To this end, 
consider the tensor automorphism 
$\theta^\vee_{}:\on{Rep}(G^\vee)\cong\on{Rep}(G^\vee)$
sending 
$V$
to  $\theta^\vee(V)=V$ with the $\theta^\vee$-twist action given by $g\cdot_{\theta^\vee} v=\theta^\vee(g)\cdot v$.
\begin{lemma}\label{twisting}
 There is a functorial isomorphism 
    of functors \[\on{Hk}_\eta\circ(\theta^\vee\otimes\on{id})\cong
    (\on{id}\times c)^*
    \on{Hk}_{\eta}:\on{Rep}(G^\vee)\otimes D(\Bun_{G}(\bbP^1)_\eta)\to D(\Bun_{G}(\bbP^1)_\eta\times\mathbb P^1).\]
    In particular, restricting to
any $x\in\mathbb P^1$, we get
 a functorial isomorphism 
    of functors \[\on{Hk}_{\eta,x}\circ(\theta^\vee\otimes\on{id})\cong\on{Hk}_{\eta,c(x)}:\on{Rep}(G^\vee)\otimes D(\Bun_{G}(\bbP^1)_\eta)\to D(\Bun_{G}(\bbP^1)_\eta).\]

\end{lemma}
\begin{proof}
We have the following diagram
\beq\label{conjugate Hecke correspondence}
\xymatrix{&\on{Hecke}_{\eta}\ar[dl]_{\overleftarrow{h}}\ar[dr]^{\overrightarrow{h}\times\pi}\ar[r]^{\tilde c}&\on{Hecke}_{\eta}\ar[dr]^{\overrightarrow{h}\times\pi}\\
\Bun_{G}(\bbP^1)_\eta&&\Bun_{G}(\bbP^1)_\eta\times\mathbb P^1\ar[r]^{\on{id}\times c}&\Bun_{G}(\bbP^1)_\eta\times\mathbb P^1}
\eeq
where $\tilde c:\on{Hecke}_{\eta}\to\on{Hecke}_{\eta}$ 
on the top is the conjugation given 
by $\tilde c(\calE,\iota,\calE',\iota',x,\phi)=(\eta(\calE),\eta(\iota),\eta(\calE'),\eta(\iota'),c(x),\eta(\phi))$.
 Then we have
    \[(\on{id}\times c)^*\on{Hk}(V,\calF)\cong (\on{id}\times c)^*(\overrightarrow{h}\times\pi)_!(\overleftarrow{h}^*\calF\otimes r^*\on{IC}_V)\cong 
(\overrightarrow{h}\times\pi)_!(\tilde c^*\overleftarrow{h}^*\calF\otimes \tilde c^*r^*\on{IC}_V)\cong\]
\[\cong(\overrightarrow{h}\times\pi)_!(\overleftarrow{h}^*\calF\otimes \tilde c^*r^*\on{IC}_V)\]
On the other hand, by \cite[Section 5.5]{Z1}, we have 
\[\tilde c^*r^*\on{IC}_V\cong r^*c_{\on{Gr}}^*\on{IC}_V\cong r^*\on{IC}_{\theta^\vee(V)}\]
where $c_{\on{Gr}}$ is the conjugation on
$(L^+G\backslash LG/L^+G)/\on{Aut}(D)$.
Thus we have 
\[(\overrightarrow{h}\times\pi)_!(\overleftarrow{h}^*\calF\otimes \tilde c^*r^*\on{IC}_V)\cong (\overrightarrow{h}\times\pi)_!(\overleftarrow{h}^*\calF\otimes r^*\on{IC}_{\theta^\vee(V)})\]
and 
altogether
we obtain the desired isomorphism of functors
\[(\on{id}\times c)^*\on{Hk}_\eta(V,\calF)
\cong(\overrightarrow{h}\times\pi)_!(\overleftarrow{h}^*\calF\otimes r^*\on{IC}_{\theta^\vee(V)})\cong\on{Hk}_\eta(\theta^\vee(V),\calF).\]

\end{proof}

Let $\on{Perf}(G^L_{-1}/G^\vee)$ and 
$\on{Perf}(\on{Loc}_{G^L}(\widetilde{\mathbb P}^1_\bbR))$
be the monoidal dg categories 
of  perfect complexes on 
$G^L_{-1}/G^\vee$ and 
$\on{Loc}_{G^L}(\widetilde{\mathbb P}^1_\bbR)$ respectively. 
From the presentation~\eqref{presentation} and \cite[(3)]{BZNP} we have a monoidal equivalence
\[\on{Perf}(\on{Loc}_{G^L}(\widetilde{\mathbb P}^1_\bbR))\cong\on{Perf}(G^L_{-1}\times^R_{G^\vee}\{\on{pt}\}/G^\vee)\cong\on{Perf}(G^L_{-1}/G^\vee)\otimes_{\on{Perf}(G^\vee/G^\vee)}\on{Perf}(\{\on{pt}\}/G^\vee).\]

\begin{lemma}\label{Tannakian}
   Let $(\calC,*)$ be a $\on{Rep}(G^\vee)$-module dg category. Suppose we 
   equip the $\on{Rep}(G^\vee)$-action 
   with a functorial  tensor isomorphism
   \[\phi_{V,\calF}:V*\calF\cong\theta^\vee(V)*\calF,\ \ \ \ \ V\in\on{Rep}(G^\vee)\text{\ \ and\ \ }\calF\in\calC.\]
   Then the $\on{Rep}(G^\vee)$-action factors through an action 
   \[\on{Perf}(G^{L}_{-1}/G^\vee)\otimes\mathcal C\to\mathcal C\]
   via the pullback $\on{Rep}(G^\vee)\to \on{Perf}(G^{L}_{-1}/G^\vee)$.
   Furthermore,
if the composition
\[m_{V,\calF}=\phi_{\theta^\vee (V),\calF}\circ\phi_{V,\calF}:V*\calF\cong\theta^\vee(V)*\calF\cong V*\calF,\ \ \ \ \ \ \ \ \ \ V\in\on{Rep}(G^\vee)\text{\ \ and\ \ }\calF\in\calC\]
is equipped with a specified tensor-compatible homotopy to the identity functor, then the tensor action of $\on{Perf}(G^{L}_{-1}/G^\vee)$ factors through  an action of the tensor product
\[\on{Perf}(G^{L}_{-1}/G^\vee)\otimes_{\on{Perf}(G^\vee/G^\vee)}\on{Perf}(\on{pt}/G^\vee)\cong\on{Perf}(\on{Loc}_{G^L}(\widetilde{\mathbb P}^1_\bbR)).\]
\end{lemma}
\begin{proof}
 In the case when the involution $\theta^\vee=\on{Id}$ is trivial, this is proved in \cite[Proposition 6.3.3]{NY}.
The same argument works in the non-trivial $\theta^\vee$ cases. Namely, 
since the map $\pi:G^L_{-1}/G^\vee\to\on{pt}/G^\vee$
is affine,
we have an equivalence
\[\on{QCoh}(G^L_{-1}/G^\vee)\cong\on{Mod}_{\calO(G^L_{-1})}(\on{QCoh}(\on{pt}/G^\vee)).\]
Thus we need to provide, for each 
$\calF\in\calC$,
a functorial morphism 
\[\mathcal O(G^L_{-1})*\calF\to\calF\]
where $\mathcal O(G^L_{-1})$ is the ring of functions on $G^L_{-1}$ viewed as an algebra object in $\on{Ind}\on{Rep}(G^\vee)$.
Note that there is a $G^\vee$-equivariant isomorphism
$\mathcal O(G^L_{-1})\cong\bigoplus_{V\in\on{Irr}(G^\vee)}\theta^\vee(V^\vee)\otimes V$, thus it suffices to define 
\[\theta^\vee(V^\vee)* V*\calF\to\calF,\ \ \ V\in\on{Rep}(G^\vee)\text{\ \ and \ \ }\calF\in\calC.\]
We take this to be the transpose of the 
tensor isomorphism $\phi_{V,\calF}$.

For the second claim, we observe that 
the action of $\on{Perf}(G^\vee/G^\vee)$ on $\calC$ given by
the pull back 
\[\on{Perf}(G^\vee/G^\vee)\to \on{Perf}(G^L_{-1}/G^\vee)\]
along the square map $g\to g\theta^\vee(g)$
is induced by 
the tensor isomorphism $m_{V,\calF}$.
Moreover,
 a trivialization of $m_{V,\calF}\cong\on{id}$
implies that this $\on{Perf}(G^\vee/G^\vee)$-action 
 factors through 
$\on{Perf}(G^\vee/G^\vee)\to \on{Perf}(\on{pt}/G^\vee)\cong\on{Rep}(G^\vee)$
followed by the original $\on{Rep}(G^\vee)$-action.
The second claim follows.

\end{proof}

\begin{prop}\label{spectral action}
    The Hecke action of $\on{Rep}(G^\vee)$
    on $D(\Bun_{G}(\bbP^1)_\eta)$ at $x\in\mathbb P^1$
    factors through an action of $\on{Perf}(\on{Loc}_{G^L}(\widetilde{\mathbb P}^1_\bbR))$ through the pullback
    \[\on{Rep}(G^\vee)\to \on{Perf}(\on{Loc}_{G^L}(\widetilde{\mathbb P}^1_\bbR))\cong\on{Perf}(G^L_{-1}\times_{G^\vee}^R\{\on{pt}\}/G^\vee).\]
\end{prop}
\begin{proof}
Consider the $\on{Rep}(G^\vee)$-Hecke action on 
$\calC=D(\Bun_{G}(\bbP^1)_\eta)$ at a fixed base point $x_0\in\mathbb P^1$.
Pick a path $\gamma$ from $c(x_0)$ to $x_0$.
Then using Lemma \ref{locally constancy} and Lemma \ref{twisting}, we can equip the $\on{Rep}(G^\vee)$-action with a tensor isomorphism
\[\phi_{V,\calF}:\on{Hk}_{\eta,x_0}(V,\calF)\cong \on{Hk}_{\eta,c(x_0)}(\theta^\vee(V),\calF)\stackrel{\gamma}\cong\on{Hk}_{\eta,x_0}(\theta^\vee(V),\calF).\]
Moreover, it follows from the construction that the composition
\[m_{V,\calF}=\phi_{\theta^\vee(V),\calF}\circ\phi_{V,\calF}:\on{Hk}_{\eta,x_0}(V,\calF)\to \on{Hk}_{\eta,x_0}(V,\calF)\]
is given by the monodromy automorphism 
along the loop $\gamma\circ c(\gamma)$
based at $x_0$.
Choose a filling disc for $\gamma\circ c(\gamma)$, which exists
because $\mathbb P^1$ is simply connected. The tensor-compatible,
homotopy-coherent transport of Lemma \ref{locally constancy} along
this disc supplies a specified tensor-compatible homotopy
$m_{V,\calF}\simeq\on{id}$, as in
\cite[Propositions 6.3.2--6.3.3]{NY}.
Now we can conclude the proof by 
applying Lemma \ref{Tannakian}.

\end{proof}
 
\subsection{Quasi-compact Whittaker sheaves}
We will need the following notion of extended principal bundles
on the twistor $\bbP^1$
in \cite[Section 5.4.2]{CY3}. 
Let $H\subset G$ be any $\eta_0$-stable closed subgroup
containing the center $Z=Z(G)$.
For any 
$z\in Z_{tor}^{\eta_0}$,
 we can form the 
 real analytic stack $\Bun_{H}(\bbP^1)_{\eta,z}$ of extended $H$-bundles
on the twistor $\bbP^1$ with central invariant $z$.
It classifies an $H$-bundle $\mE$ on $\bbP^1$
together with an isomorphism $\iota:\mE\is \eta(\mE)$
such that the composition
\[z\cdot\on{id}:\mE\stackrel{\iota}\longrightarrow \eta(\mE)\stackrel{\eta(\iota)}\longrightarrow \eta(\eta(\mE))\]
is equal to multiplication by $z$.
For any finite subgroup $A\subset Z_{tor}^{\eta_0}$,
we set $\Bun_H(\bbP^1)_{\eta,A}=\bigsqcup_{z\in A}\Bun_H(\bbP^1)_{\eta,z}$.

\begin{lemma}\label{qs=qc}
Let $\eta_0'=\on{Ad}_g\circ\eta_0$ 
be a conjugation in the inner class of $\eta_0$ with
$a^{}=g\eta_0(g)\in Z_{tor}^{\eta_0}$.
Then there is a canonical isomorphism
\begin{equation}\label{eta=eta'}
    \Bun_G(\bbP^1)_{\eta'}\cong\Bun_G(\bbP^1)_{\eta,a}
\end{equation}
\end{lemma}
\begin{proof}
  This follows from the proof of Lemma \ref{pure inner, inner} (1).
\end{proof}

\begin{example}\label{SL_2(R) bundle}
For compact conjugation $\eta_0=\eta_{0,c}(h)=(\bar h^t)^{-1}$ of $G=\SL_2$ and
$g=\on{diag}(i,-i)$, one has
 $\eta_{0,c}(g)=g$, $g\eta_{0,c}(g)=-I_2$, $
 \eta'_0=\on{Ad}_g\eta_{0,c}$,
 $G^{\eta'_0}=\mathrm{SU}(1,1)\simeq\SL_2(\mathbb R)$
and Lemma~\ref{qs=qc} gives the isomorphism of 
\[
 \Bun_{\SL_2(\mathbb R)}(\widetilde{\mathbb P}^1_\bbR)
 \cong \Bun_{\SL_2}(\mathbb P^1)_{\eta'}
 \simeq\Bun_{\SL_2}(\mathbb P^1)_{\eta_c,-I_2}.
\]
\end{example}

For the rest of the section 
we fix a  distinguished involution $\theta_0\in\on{Aut}(G,B,T,\{x_\alpha\}_{\alpha\in\Delta})$ and a 
pinned compatible compact conjugation 
$\eta_{0,c}$  in \cite[Section 3]{A} such that 
$\eta_{0,c}(x_\alpha)=-x_{-\alpha}, \alpha\in\Delta$
and 
$\eta_0=\theta_0\circ\eta_{0,c}=\eta_{0,c}\circ\theta_0$
is a quasi-compact conjugation.
Let $2\check\rho$ be the sum of 
 positive co-roots determined by the pair $(T,B)$.
According to \cite[Lemma 5.3 and 5.4]{AV}, 
    the Tits lift $n_0\in N_G(T)$
   of the longest element $w_0\in W=N_G(T)/T$ satisfies 
 $n_0=\eta_{0,c}(n_0)=\theta_0(n_0)=\eta_0(n_0)$
and $n_0^2=2\check\rho(-1)$.
It follows that 
 \[\sigma_0=\on{Ad}_{n_0}\circ\eta_0\]
 is a quasi-split conjugation in the inner class of $\eta_0$.
 Indeed,  since the compact conjugation $\eta_{0,c}$ maps $B$ to the opposite Borel $B^{op}=\on{Ad}_{n_0}B$, we have
$B=\sigma_0(B)$.

Let $\omega^{1/2}=\calO(-1)$ be a square root of the canonical bundle 
$\omega=\calO(-2)$
of $\bbP^1$ and 
define \[\check\rho(\omega):=2\check\rho(\omega^{1/2})\in\Bun_T(\bbP^1).\]
Consider the fiber product 
 \[\Bun_B^{\check\rho(\omega)}(\bbP^1)=\Bun_{B}(\bbP^1)\times_{\Bun_{T}(\bbP^1)}\{\check\rho(\omega)\} \]
of the natural map 
$\Bun_B(\bbP^1)\to \Bun_T(\bbP^1)$
over $\check\rho(\omega)$.
Thus $\Bun_B^{\check\rho(\omega)}(\bbP^1)$ classifies maps 
$\mathbb P^1\to\on{pt}/B$ such that the composed map 
$\mathbb P^1\to\on{pt}/T$ is isomorphic to $\check\rho(\omega)$.
We have a natural 
evaluation map 
\[\on{ev}:\Bun_B^{\check\rho(\omega)}(\bbP^1)\to\bbC\]
given as follows. 
Let $N=[B,B]$ be the unipotent radical. 
Consider the semi-direct product 
$N\rtimes_{2\check\rho}\mathbb G_m$ with respect to the 
$\mathbb G_m$-action given by $t\cdot n=\on{Ad}_{2\check\rho(t)}n$, $t\in\mathbb G_m,n\in N$.
Then alternatively the stack $\Bun_B^{\check\rho(\omega)}(\bbP^1)$ is represented by maps
$\mathbb P^1\to\on{pt}/N\rtimes_{2\check\rho}\mathbb G_m$
such that the composed map $\mathbb P^1\to\on{pt}/\mathbb G_m$
is isomorphic to $\omega^{1/2}$.
The projection to each simple-root space gives rise to a map
\[f:N\to N/[N,N]\cong\prod_{\alpha\in\Delta}\mathbb G_a\stackrel{+}\to\mathbb G_a\]
satisfying $f(\on{Ad}_{2\check\rho}(t)n)=t^2f(n)$.
Thus we get a map
\beq\label{sq}
N\rtimes_{2\check\rho}\bbG_m\to\mathbb G_a\rtimes\bbG_m, \ \ (n,t)\to (f(n),t^2)
\eeq
between the semi-direct products which induces the promised evaluation map
\beq\label{ev}
\on{ev}:\Bun_B^{\check\rho(\omega)}(\bbP^1)\to
\Bun^{\omega}_{\mathbb G_a\rtimes\bbG_m}(\bbP^1)\cong \on{H}^1(\bbP^1,\omega)\cong
\bbC
\eeq
where $\Bun^{\omega}_{\mathbb G_a\rtimes\bbG_m}(\bbP^1)$
is the stack classifying maps  $\mathbb P^1\to\on{pt}/\mathbb G_a\rtimes\bbG_m$ such that the composed map $\bbP^1\to\on{pt}/\bbG_m$ is isomorphic to $\omega$.
We can form  the correspondence
\beq\label{Wh cor}
\bbC\stackrel{\on{ev}}
\longleftarrow\Bun_B^{\check\rho(\omega)}(\bbP^1)\stackrel{h}\longrightarrow\Bun_G(\bbP^1)
\eeq
where $h$ is the  map $\Bun_B^{\check\rho(\omega)}(\bbP^1)\stackrel{\pr}\to \Bun_B(\bbP^1)\to\Bun_G(\bbP^1)$.
\\

Note that
$T=\sigma_0(T)$, $N=\sigma_0(N)$
and  $2\check\rho(-1)\in Z^{\sigma_0}_{tor}$.
Hence we can 
consider the stacks 
$\Bun_{T}(\bbP^1)_{\sigma,2\check\rho(-1)}$, 
$\Bun_{B}(\bbP^1)_{\sigma,2\check\rho(-1)}$, $\Bun_{G}(\bbP^1)_{\sigma,2\check\rho(-1)}$
of extended  $T,B,G$-bundles on twistor $\bbP^1$
with central invariant  
$2\check\rho(-1)\in Z^{\sigma_0}_{tor}$.

\begin{lemma}
The $T$-bundle $\check\rho(\omega)\in\Bun_{T}(\bbP^1)_{}$
  admits a canonical
    descent \[(\check\rho(\omega),\iota)\in\Bun_{T}(\bbP^1)_{\sigma,2\check\rho(-1)}.\]
    That is, there is a canonical isomorphism
$\iota:\check\rho(\omega)\cong\sigma(\check\rho(\omega))$
    such that \[2\check\rho(-1)\on{id}:\check\rho(\omega)\stackrel{\iota}\to\sigma(\check\rho(\omega))\stackrel{\sigma(\iota)}\to\sigma^2(\check\rho(\omega)).\]

\end{lemma}
\begin{proof}
Let $\Bun_{\bG_m}(\bbP^1)_{\sigma,-1}$
be the extended $\bG_m$-bundles on twistor $\bbP^1$
with central invariant $-1$ with respect to the split conjugation  $\sigma_0:\bG_m\to\bG_m, \sigma_0(t)=\bar t$.
Since $2\check\rho:\bG_m\to T$ satisfies
$2\check\rho(\sigma_0(t))=\sigma_0(2\check\rho(t))$, it follows that the push-forward along $2\check\rho$ induces a map
\[2\check\rho:\Bun_{\bG_m}(\bbP^1)_{\sigma,-1}\to \Bun_{T}(\bbP^1)_{\sigma,2\check\rho(-1)}.\]
Note that 
the quaternionic structure 
$(\omega^{1/2},j_{\omega^{1/2}})$ in Example \ref{O(-1)} 
can be described as
an isomorphism 
$j_{\omega^{1/2}}:\omega^{1/2}\cong \sigma(\omega^{1/2})$
satisfying $\sigma(j_{\omega^{1/2}})\circ j_{\omega^{1/2}}=-1$, that is, $(\omega^{1/2},j_{\omega^{1/2}})\in\Bun_{\bG_m}(\bbP^1)_{\sigma,-1}$.
Then we get the desired descent
\[(\check\rho(\omega),\iota)=2\check\rho((\omega^{1/2},j_{\omega^{1/2}}))\in\Bun_{T}(\bbP^1)_{\sigma,2\check\rho(-1)} \]
\end{proof}
Consider the fiber product
 \[\Bun_B^{\check\rho(\omega)}(\bbP^1)_{\sigma,2\check\rho(-1)}=\Bun_{B}(\bbP^1)_{\sigma,2\check\rho(-1)}\times_{\Bun_{T}(\bbP^1)_{\sigma,2\check\rho(-1)}}\{(\check\rho(\omega),\iota)\}\]
 that classifies 
extended $B$-bundles on twistor $\bbP^1$ with central invariant $2\check\rho(-1)$
such that the induced extended $T$-bundle on twistor $\bbP^1$ is isomorphic to $(\check\rho(\omega),\iota)$. Alternatively, we have 
 \[\Bun_B^{\check\rho(\omega)}(\bbP^1)_{\sigma,2\check\rho(-1)}\cong
\Bun^{\omega^{1/2}}_{N\rtimes_{2\check\rho}\bG_m}(\bbP^1)_{\sigma,-1}\cong
 \Bun_{N\rtimes_{2\check\rho}\bG_m}(\bbP^1)_{\sigma,-1}\times_{\Bun_{\bG_m}(\bbP^1)_{\sigma,-1}}\{(\omega^{1/2},\iota_{\omega^{1/2}})\}\]
 that classifies 
extended $N\rtimes_{2\check\rho}\bG_m$-bundles on twistor $\bbP^1$ with central invariant $-1$
such that the induced extended $\bG_m$-bundle on twistor $\bbP^1$ is isomorphic to $(\omega^{1/2},\iota_{\omega^{1/2}})$.
\begin{lemma}\label{ev_R}
    There is a unique real evaluation map 
    \[\on{ev}_\bbR:\Bun_B^{\check\rho(\omega)}(\bbP^1)_{\sigma,2\check\rho(-1)}\to\bbR\]
    that fits into the following commutative diagram
   \[\xymatrix{\Bun_B^{\check\rho(\omega)}(\bbP^1)_{\sigma,2\check\rho(-1)}\ar[r]^{\ \ \ \ \ \ \on{ev}_\bbR}\ar[d]&\mathbb R\ar[d]\\
   \Bun_B^{\check\rho(\omega)}(\bbP^1)_{}\ar[r]^{\ \ \ \ \ \ \on{ev}}&\mathbb C}\]
   where the left vertical map sends an  extended $B$-bundle $(\calE_B,\iota)$ to the underlying complex $B$-bundle $\calE_B$ 
   and the right vertical map is the natural inclusion map.
\end{lemma}
\begin{proof}
Note that $(\omega,\iota)=(\omega^{1/2},j_{\omega^{1/2}})^{\otimes 2}\in\Bun_{\bG_m}(\bbP^1)_\sigma$ and 
it follows that the map $N\rtimes_{2\check\rho}\bG_m\to\mathbb G_a\rtimes\bbG_m, (n,t)\mapsto(f(n),t^2)$ in~\eqref{sq}
 induces a map 
\[\Bun_B^{\check\rho(\omega)}(\bbP^1)_{\sigma,2\check\rho(-1)}\cong\Bun^{\omega^{1/2}}_{N\rtimes_{2\check\rho}\bG_m}(\bbP^1)_{\sigma,-1}\to
\Bun^{\omega}_{\mathbb G_a\rtimes\bbG_m}(\bbP^1)_\sigma.\]
The isomorphism
\[
\Bun^{\omega}_{\mathbb G_a\rtimes\bbG_m}(\bbP^1)\cong\on{H}^1(\bbP^1,\omega)\cong\bC
\]
identifies $\sigma$ with complex conjugation. Taking real points gives
$\Bun^{\omega}_{\mathbb G_a\rtimes\bbG_m}(\bbP^1)_\sigma\cong\bbR$.
Altogether, we see that the composition 
\[\Bun_B^{\check\rho(\omega)}(\bbP^1)_{\sigma,2\check\rho(-1)}\to\Bun_B^{\check\rho(\omega)}(\bbP^1)\stackrel{\on{ev}}\to\bC\] factors uniquely through a real evaluation map 
\[\on{ev}_\bbR:\Bun_B^{\check\rho(\omega)}(\bbP^1)_{\sigma,2\check\rho(-1)}\to\Bun^{\omega}_{\mathbb G_a\rtimes\bbG_m}(\bbP^1)_\sigma\cong\bbR.\]

\end{proof}

From Lemma \ref{qs=qc},
there is an isomorphism 
\[\Bun_G(\bbP^1)_{\sigma,2\check\rho(-1)}\cong\Bun_G(\bbP^1)_\eta.\]
Combining 
with
Lemma \ref{ev_R} and  Lemma \ref{qs=qc}, we see that the correspondence in~\eqref{Wh cor} induces a correspondence 
 \beq\label{Wh cor R}
\bbR\stackrel{\on{ev}_\eta}
\longleftarrow\Bun_B^{\check\rho(\omega)}(\bbP^1)_{\sigma,2\check\rho(-1)}\stackrel{h_\eta}\longrightarrow\Bun_G(\bbP^1)_{\sigma,2\check\rho(-1)}\cong
\Bun_G(\bbP^1)_\eta
\eeq
Let $\underline{\bbC}_{\mathbb R_{\geq 0}}\in D(\bbR)$ be the constant sheaf on the non-negative  real line $\mathbb R_{\geq0}\subset\bbR$.

\begin{definition}
    The quasi-compact Whittaker sheaf 
    on $\Bun_G(\bbP^1)_\eta$ is defined as
\[\on{Wh}_\eta=(h_\eta)_!\on{ev}_\eta^*(\underline{\bbC}_{\mathbb R_{\geq 0}})[\dim_\bbC B]\in D(\Bun_G(\bbP^1)_\eta).\]
We will also write $\on{Wh}_{G_\bbR}\in D(\Bun_{G_\bbR}(\widetilde{\mathbb P}^1_\bbR))$
for the  Whittaker sheaf 
to emphasize the quasi-compact real form $G_\bbR$.
\end{definition} 
    
\begin{example}\label{Wh GL2 quaternionic}
Consider the quasi-compact real form $\GL_1(\bbH)$ of $\GL_2$ in Example \ref{O(-1)}.
We have 
$\check\rho(\omega)=\calO(-1)\oplus\calO(1)$
and 
the correspondence~\eqref{Wh cor R} is
\[
 \bbR\stackrel{\on{id}}\longleftarrow
 \on{Ext}^1(\calO(1),\calO(-1))_\bbR\cong\bbR
 \stackrel{h_\eta}\longrightarrow
 \Bun_{\GL_1(\bbH)}(\widetilde{\mathbb P}^1_\bbR),
\]
where $h_\eta(r)=E_r$ is the quaternionic extension
$0\to\calO(-1)\to E_r\to\calO(1)\to0$ with 
 underlying complex rank two bundle $\calO\oplus\calO$ for $r\ne0$ and
$\calO(-1)\oplus\calO(1)$ for $r=0$.
Thus \[\on{Wh}_{\GL_1(\bbH)}=(h_\eta)_!
\underline{\bbC}_{[0,\infty)}[3]\in D(\Bun_{\GL_1(\bbH)}(\widetilde{\mathbb P}^1_\bbR))\] is extended by zero from the
finite-type open substack $ U=U_+\sqcup U_-$
 with
\[
 U_+\cong\on{pt}/\on{Aut}(E_{1})\cong
 \on{pt}/\GL_1(\bbH),\ \ \ U_-\cong
 \on{pt}/\on{Aut}(E_0)
 \cong\on{pt}/(\bbR^\times)^2\ltimes\bbR^3.
\]
The unipotent radical 
of $\on{Aut}(E_0)\cong(\bbR^\times)^2\ltimes\bbR^3$
is the three-dimensional real space of
sections of $\calO(2)$.
Let $j:U_+\ra U$ and
$i:U_-\ra U$ be the natural inclusions and let
$\calL_{1,0},\calL_{0,1}$ be the two diagonal sign local systems on $U_-$
corresponding to the character 
$\chi_{1,0},\chi_{0,1}:\pi_0((\bbR^\times)^2\ltimes\bbR^3)\cong\mu_2\times\mu_2\to\mu_2$ in Example \ref{example GL_2 abelian}.
The action of the central element $-I$ gives a decomposition \begin{equation}\label{Wh GL2 decomposition}
 \on{Wh}_{\GL_1(\bbH)}\cong
 \on{Wh}_{+}\oplus\on{Wh}_{-}
\end{equation}
where the $-$-summand
\[\on{Wh}_{-}\cong i_*\calL_{1,0}[-2]\oplus i_*\calL_{0,1}[-2]\]
is supported on $U_-$.
The $+1$-summand $\on{Wh}_{+}$ is 
supported on $U$ and is given by the nonsplit extension
\begin{equation}\label{Wh GL2 extension}
 j_!\underline{\bbC}_{U_+}[1]
 \longrightarrow\on{Wh}_{+}
 \longrightarrow Rj_*\underline{\bbC}_{U_+}[-2]
 \xrightarrow{\epsilon}j_!\underline{\bbC}_{U_+}[2],
\end{equation}
whose class generates
\[
 \on{Ext}^4_{U}
 (Rj_*\underline{\bbC}_{U_+},
  j_!\underline{\bbC}_{U_+})
 \cong H^4(B\GL_1(\bbH),\bbC)\cong\bbC.
\]

\end{example}

\begin{remark}\label{Wh for GL_2(R)}
(1) Consider the inverse isomorphism
 \begin{equation}\label{tau}
\tau=(\omega^{-1/2},j_{\omega^{-1/2}})\otimes(-):\Bun_{\GL_1(\bbH)}(\widetilde{\mathbb P}^1_\bbR)\cong \Bun_{\GL_2(\bbR)}(\widetilde{\mathbb P}^1_\bbR)\end{equation}
in Example~\ref{O(-1)}. Then
the image 
\[
\on{Wh}_{\GL_2(\bbR)}=\tau_!\on{Wh}_{\GL_1(\bbH)}\in D(\Bun_{\GL_2(\bbR)}(\widetilde{\mathbb P}^1_\bbR)) 
\]
can be viewed as the Whittaker sheaf for the 
split real form $\GL_2(\bbR)$ and 
 has the same decomposition and
extension~\eqref{Wh GL2 decomposition}--\eqref{Wh GL2 extension} over the locus of $\GL_2(\bbR)$-bundles with underlying 
$\GL_2$-bundles 
$\calO(1)\oplus\calO(1)$
and $\calO\oplus\calO(2)$.
Equivalently, it is the $!$-pushforward of
$\underline{\bbC}_{[0,\infty)}[3]$ along the translated family
$0\to\calO\to E_r\otimes\calO(1)\to\calO(2)\to0$.

(2) The same construction applies to the compact real form $G_\bbR=\on{SU}(2)$ of $G=\SL_2$, yielding the compact Whittaker sheaf
\[
\on{Wh}_{\on{SU}(2)}\in D(\Bun_{\on{SU}(2)}(\widetilde{\mathbb P}^1_\bbR)).
\]
However, unlike in the case of $\GL_2$, we do not have an analogous construction of the Whittaker sheaf for the split real form $\SL_2(\bbR)$ due to the absence of the identification~\eqref{tau}.
\end{remark}

\subsection{Geometric Langlands functor}\label{twistor Langlands}
Consider the functor
\[w_\eta:\on{Perf}(\Loc_{G^L}(\widetilde{\mathbb P}^1_\bbR))\to D(\Bun_G(\bbP^1)_\eta),\ \ \ \ \calF\to\calF*\on{Wh}_\eta.\]
Since $D(\Bun_G(\bbP^1)_\eta)$
is co-complete,
 it extends to a continuous functor
\[\on{Ind}(w_\eta):\on{QCoh}(\Loc_{G^L}(\widetilde{\mathbb P}^1_\bbR))\cong\on{Ind}(\on{Perf}(\Loc_{G^L}(\widetilde{\mathbb P}^1_\bbR)))\to D(\Bun_G(\bbP^1)_\eta)\]
and we denote by 
\[\on{Ind}(w_\eta)^R:D(\Bun_G(\bbP^1)_\eta)\to \on{QCoh}(\Loc_{G^L}(\widetilde{\mathbb P}^1_\bbR))\]
its right adjoint.
Let $D_!(\Bun_G(\bbP^1)_\eta)\subset D(\Bun_G(\bbP^1)_\eta)$
be the full subcategory of  constructible complexes that are extensions by zero
from finite-type substacks.
Note that we have $\on{Wh}_\eta\in D_!(\Bun_G(\bbP^1)_\eta)$.

\begin{conjecture}\label{GL for twistor}
The functor $\on{Ind}(w_\eta)^R$
restricts to an equivalence 
\[\Psi_\eta:D_!(\Bun_G(\bbP^1)_\eta)\cong\on{Coh}(\Loc_{G^L}(\widetilde{\mathbb P}^1_\bbR))\]
sending the 
quasi-compact Whittaker sheaf $\on{Wh}_\eta$ to the 
structure sheaf 
    $\calO_{\on{Loc}_{G^L}(\widetilde{\mathbb P}^1_\bbR)}$.
\end{conjecture}

\begin{example}
Preserve the setup in Example \ref{Wh GL2 quaternionic}.
The conjectures above say that there are equivalences
\[D_!(\Bun_{\GL_1(\mathbb H)}(\widetilde{\mathbb P}^1_\bbR))\stackrel{\tau_!}\cong
D_!(\Bun_{\GL_2(\mathbb R)}(\widetilde{\mathbb P}^1_\bbR))
\cong
\on{Coh}(\on{Loc}_{\GL_2^L}(\widetilde{\mathbb P}^1_\bbR))\]
under which the respective Whittaker sheaves $\on{Wh}_{\GL_1(\bbH)}$ and $\on{Wh}_{\GL_2(\bbR)}$ correspond to the structure sheaf $\calO_{\on{Loc}_{\GL_2^L}(\widetilde{\mathbb P}^1_\bbR)}$. The existence of an equivalence is established in Theorem \ref{GL2 derived equivalences}; the stated Whittaker normalization remains conjectural.
\end{example}

\subsection{Extended spectral actions}
We fix a finite subgroup $A\subset Z^{\eta_0}_{tor}$ and let $\Bun_G(\mathbb P^1)_{\eta,A}$
be the real analytic stack of extended $G$-bundles on twistor $\mathbb P^1$
with central invariants in $A$.

We shall introduce the extended Hecke correspondence.
To this end, 
put $n=|A|$ and fix a primitive $n$-th root $\xi$.
For each $a\in A$, we consider the $A$-torsor over $\mathbb G_m$:
\[\pi_a:\mathcal P_a=(\mathbb G_m\times A)/\mu_n\to\mathbb G_m\]
where $\mu_n$ acts on $\mathbb G_m\times A$
by the formula $\xi(u,s)=(u\xi^{-1},as)$
and $\pi_a([u,s])=t=u^n$.
Choose $q$ with $q^2=\xi$ and $q^n=-1$. Then $q^{-1}$ provides a lifting of 
the antipodal involution 
$c:\mathbb G_m\to\mathbb G_m, c(t)=\frac{-1}{\bar t}$ to an
 anti-holomorphic map 
\[\eta_{\calP_a}:\calP_a\to\calP_a\ \ [u,s]\to [\frac{q^{-1}}{\bar u},s]\]
satisfying 
$\eta_{\calP_a}^2([u,s])=[\xi^{-1}u,s]=[u,a^{-1}s]$.
Let $\eta(\calP_a)=c^*\calP_a\times^{A,\eta_0}A=c^*\calP_a$ (since $A$ is fixed by $\eta_0$).
It follows that there is an isomorphism
of $A$-torsors
\[\iota_{\calP_a}:\calP_a\cong\eta(\calP_a)\]
such that 
\[\eta(\iota_{\calP_a})\circ\iota_{\calP_a}=a^{-1}\on{id}\]
As $a$ varies over $A$, we get an $A$-torsor 
over $\mathbb G_m\times A$
\[\pi_A:\mathcal P_A\to\mathbb G_m\times A\]
and an isomorphism
\[\iota_{\calP_A}:\calP_A\cong\eta(\calP_A)=(c\times\on{id})^*\calP_A\]
such that 
\[\eta(\iota_{\calP_A})\circ\iota_{\calP_A}=\on{inv}_A\on{id}.\]

Consider the stack of extended Hecke modifications $\on{Hecke}_{\eta,A}$
 classifying $a\in A$ and triples
$((\calE,\iota),(\calE',\iota'),\phi)$
where $(\calE,\iota),(\calE',\iota')\in\Bun_{G}(\bbP^1)_{\eta,A}$ and 
\[
\phi:\calE|_{\bG_m}\cong\calE'|_{\bG_m}\times^A\mathcal P_a\] such that the following diagram is commutative
\begin{equation}\label{square}
\xymatrix{\calE|_{\bG_m}\ar[r]^{\phi\ \ }\ar[d]^\iota&\calE'|_{\bG_m}\times^A\mathcal P_a\ar[d]^{\iota'\times\iota_{\calP_a}}\\
\eta(\calE)|_{\bG_m}\ar[r]^{\eta(\phi)\ \ \ }&\eta(\calE'|_{\bG_m}\times^A\mathcal P_a)}.
\end{equation}

We have natural projection maps
\beq\label{ext modification}
\Bun_{G}(\bbP^1)_{\eta,A}\stackrel{\overleftarrow{h_A}}\longleftarrow
\on{Hecke}_{\eta,A}\stackrel{\overrightarrow{h_A}}\longrightarrow\Bun_{G}(\bbP^1)_{\eta,A}
\eeq
given by 
natural projections $\overleftarrow{h_A}(\calE,\calE',\phi)=\calE$
and $\overrightarrow{h_A}(\calE,\calE',\phi)=\calE'$.
We write $\on{Hecke}_{\eta,a}\subset\on{Hecke}_{\eta,A}$ the fiber over $a\in A$
and $\overleftarrow{h_a},\overrightarrow{h_a}$
the corresponding projections to $\Bun_{G}(\mathbb P^1)_{\eta,A}$.

\begin{lemma}\label{rel}
 (1)   There is a natural relative position morphism
    \[r_A:\on{Hecke}_{\eta,A}\longrightarrow L^+G\backslash\tilde LG_A/L^+G,\ \ r_A((\calE,\iota),(\calE',\iota'),\phi)=\phi|_{D}\]
    where $1\to LG\to\tilde LG_A\stackrel{c}\to A\to 1$ is the extension in Lemma~\ref{extension}.

 (2) Let $((\calE,\iota),(\calE',\iota'),\phi)\in\on{Hecke}_{\eta,a}$.
 Then
 the central invariants 
 $b$ and $b'$
 of $(\calE,\iota)$ and $(\calE',\iota')$
 are related by 
 $b=b'a^{-1}$.

\end{lemma}
\begin{proof}
Note that the pullback $[n]^*\calP_a\cong\mathbb G_{m}\times A$
along the $\mu_n$-covering $[n]:\mathbb G_{m,u}\to\mathbb G_{m,t}, u\to t=u^n$
is trivial.
    Pick trivializations of $\calE$ and $\calE'$ on $D$. Then 
    \begin{equation}\label{[n]}
        [n]^*\phi:[n]^*\calE\cong [n]^*(\calE'\times^A\calP_a)\cong [n]^*\calE'
    \end{equation}
        gives rise to an element 
    $g=g(u)\in G(E)$ satisfying 
     \[g^{-1}(u)(\xi\cdot g)(u)=g^{-1}(u)g(\xi u)=a^{-1}\in A.\]
Indeed, the tautological section $s:\mathbb G_m\to \mathbb G_m\times A\cong [n]^*\mathcal P_a, s(u)=[u,1]$ satisfies $s(\xi u)=s(u)a$,
so the matrix element $g$ of $[n]^*\phi$ satisfies $g(\xi u)=a^{-1}g(u)$.
Thus $g\in \tilde LG_A$
and its image in $L^+G\backslash\tilde LG_A/L^+G$ is independent of the choice of the trivializations. Part (1) follows.
The compatibility diagram~\eqref{square}
implies $b=b'a^{-1}$. Part (2) follows.

\end{proof}

Using the monoidal equivalence~\eqref{ext Sat},
the correspondence~\eqref{ext modification}
and the map $r_A$ above, we can define 
the extended Hecke action at $0$ as 
\begin{equation}\label{extended Hk eta}
    \on{Hk}_{\eta,0,A}:\on{Rep}(G^\vee_A)\otimes D(\Bun_{G}(\bbP^1)_{\eta,A})\to D(\Bun_{G}(\bbP^1)_{\eta,A})
\end{equation}
\[\on{Hk}_{\eta,0,A}(V,\calF)=\overrightarrow{h_A}_!(\overleftarrow{h_A}^*(\calF)\otimes r_A^*(\on{IC}_V)).\]
Consider the extended local system on twistor $\mathbb P^1$:
\begin{equation}\label{ext loc}
    \on{Loc}_{G^L}(\widetilde{\mathbb P}^1_{\bbR})_A=
G^L_{-1}\times_{G^\vee}^R\{\on{pt}\}/G^\vee_A\cong TX^\vee[-1]/G^\vee_A
\end{equation}
where $G^\vee_A$ acts through the quotient map 
$G^\vee_A\to G^\vee$.
Thus $\on{Loc}_{G^L}(\widetilde{\mathbb P}^1_{\bbR})_A$ is an $A^\vee$-gerbe over $\on{Loc}_{G^L}(\widetilde{\mathbb P}^1_{\bbR})\cong G^L_{-1}\times_{G^\vee}^R\{\on{pt}\}/G^\vee\cong TX^\vee[-1]/G^\vee$ and for any $a\in A$ we denote by $\on{Coh}(\on{Loc}_{G^L}(\widetilde{\mathbb P}^1_{\bbR})_A)_a\subset \on{Coh}(\on{Loc}_{G^L}(\widetilde{\mathbb P}^1_{\bbR})_A)$ the full subcategory of twisted sheaves on $\on{Loc}_{G^L}(\widetilde{\mathbb P}^1_{\bbR})_A$ of weight $\chi_a:A^\vee\to\mathbb G_m$.

It follows from Proposition \ref{spectral action}, that the functor  
    \[\on{Rep}(G^\vee_A)\times\on{Perf}(\on{Loc}_{G^L}(\widetilde{\mathbb P}^1_\bbR))\to D(\Bun_{G}(\bbP^1)_{\eta,A}),\ \ (W,\calF)\to W*w_{\eta}(\calF)\]
    factors through the tensor product
    \[\on{Rep}(G_A^\vee)\otimes_{\on{Rep}(G^\vee)}\on{Perf}(\on{Loc}_{G^L}(\widetilde{\mathbb P}^1_\bbR))\cong
    \on{Perf}(\on{Loc}_{G^L}(\widetilde{\mathbb P}^1_\bbR)\times_{\on{pt}/G^\vee}\on{pt}/G^\vee_A)\cong \on{Perf}(\on{Loc}_{G^L}(\widetilde{\mathbb P}^1_\bbR)_A)\]
    and gives rise to a functor
\[w_{\eta,A}:\on{Perf}(\on{Loc}_{G^L}(\widetilde{\mathbb P}^1_\bbR)_A)\to D(\Bun_{G}(\bbP^1)_{\eta,A}).\]
Consider the right adjoint of the ind-completion of 
$w_{\eta,A}$ as before:
\[
\on{Ind}(w_{\eta,A})^R:
D(\Bun_G(\bbP^1)_{\eta,A})\to
\on{QCoh}(\on{Loc}_{G^L}(\widetilde{\mathbb P}^1_\bbR)_A).
\]

\begin{conjecture}\label{extended twistor}
The functor $\on{Ind}(w_{\eta,A})^R$ above restricts to an equivalence
    \[\Psi_{\eta,A}:D_!(\Bun_G(\bbP^1)_{\eta,A})\cong
\on{Coh}(\on{Loc}_{G^L}(\widetilde{\mathbb P}^1_\bbR)_A)\]
    sending the 
    quasi-compact Whittaker sheaf $\on{Wh}_\eta\in D_!(\Bun_{G}(\bbP^1)_{\eta,e})$ to the
    structure sheaf 
    $\calO_{\on{Loc}_{G^L}(\widetilde{\mathbb P}^1_\bbR)}\in \on{Coh}(\on{Loc}_{G^L} (\widetilde{\mathbb P}^1_\bbR)_A)_e$
    of $\on{Loc}_{G^L}(\widetilde{\mathbb P}^1_\bbR)$.
 Moreover, for any $a\in A$, it restricts to an 
equivalence of categories
\[\Psi_{\eta,a}:D_!(\Bun_{G}(\bbP^1)_{\eta,a^{-1}})\cong\on{Coh}(\on{Loc}_{G^L}(\widetilde{\mathbb P}^1_\bbR)_A)_a.\]

\end{conjecture}

By the same reasoning as in the loop symmetric spaces setting, 
Conjecture \ref{extended twistor}
extends the geometric Langlands on twistor $\bbP^1$ in Conjecture~\ref{GL for twistor}
to
all real forms in the inner class of $\eta_0$ (not just those which are in the pure inner class of $\eta_0$).

\begin{example}
Preserve the setup in Example \ref{SL_2(R) bundle}.
The conjectures above say that there is an equivalence
\[
D_!(\Bun_{\SL_2(\mathbb R)}(\widetilde{\mathbb P}^1_\bbR))\cong\on{Coh}(\on{Loc}_{\SL_2^L}(\widetilde{\mathbb P}^1_\bbR)_A)_{-I_2}.\]
    The fact that the spectral category consists of twisted coherent sheaves on $\on{Loc}_{\SL_2^L}(\widetilde{\mathbb P}^1_\bbR)$ and hence does not contain the structure sheaf $\calO_{\on{Loc}_{\SL_2^L}(\widetilde{\mathbb P}^1_\bbR)}$ is consistent with the absence of a Whittaker sheaf for $\SL_2(\bbR)$, as discussed in Remark \ref{Wh for GL_2(R)}.
\end{example}

On the other hand,
if the center of $G$ is connected then extended
Conjecture~\ref{extended twistor}
follows from Conjecture~\ref{GL for twistor}: 

\begin{lemma}\label{connected center global}
Assume $Z(G)$ is connected, and choose $\tilde\chi_a$ as in
Lemma~\ref{connected center local}.

(1) The autoequivalence
$\on{Hk}_{\eta,0,A}(\tilde\chi_a,-)$ of
$D_!(\Bun_G(\bbP^1)_{\eta,A})$ is
$\on{Rep}(G^\vee)$-Hecke equivariant, restricts to
\begin{equation}\label{global sector shift}
 \on{Hk}_{\eta,0,A}(\tilde\chi_a,-):D_!(\Bun_G(\bbP^1)_{\eta,a'})
 \cong
 D_!(\Bun_G(\bbP^1)_{\eta,a'a^{-1}}),
\end{equation}
and satisfies
\[
 \Psi_{\eta,A}\circ\on{Hk}_{\eta,0,A}(\tilde\chi_a,\calF)\cong
 \Psi_{\eta,A}(\calF)\otimes\tilde\chi_a.
\]

(2) Conjecture~\ref{GL for twistor} implies
Conjecture~\ref{extended twistor}.
\end{lemma}
\begin{proof}
Part (1) follows from Lemma \ref{rel} (2)
and 
part (2) follows from (1) in the case $a'=e$.
\end{proof}

\begin{example}\label{GL real quaternionic Hecke}
Let $G=\GL_{2}$, 
$G^{\eta_0}=\GL_1(\bbH)$, 
$G^{\eta'_0}=\GL_2(\bbR)$, 
$\eta_0(g)=J_{2}\bar{g}J_{2}^{-1}$,
$\eta'_0(g)=\on{Ad}_{J_{2}}\circ\eta_0(g)=\bar{g}$
in Example \ref{GL_n}.
Let $A=\{\pm I_{2}\}$, $a=-I_{2}=J_2^{2}$,
and 
 the character $\tilde\chi_{a}(M,z)=z$ of
Example~\ref{GL central Hecke}.
Under the 
 isomorphisms 
 $\Bun_{\GL_2}(\bbP^1)_{\eta,a^{-1}}\cong \Bun_{\GL_2(\bbR)}(\widetilde{\mathbb P}^1_\bbR)$
in Lemma \ref{qs=qc}, the functor~\eqref{global sector shift} becomes
 \[\on{Hk}_{\eta,0,A}(\tilde\chi_a,-)\cong \tau_!:D_!(\Bun_{\GL_1(\bbH)}(\widetilde{\mathbb P}^1_\bbR))
 \cong D_!(\Bun_{\GL_2(\bbR)}(\widetilde{\mathbb P}^1_\bbR))\]
where 
$
\tau=(\omega^{-1/2},j_{\omega^{-1/2}})\otimes (-):\Bun_{\GL_1(\bbH)}(\widetilde{\mathbb P}^1_\bbR)
 \xrightarrow{\sim}
 \Bun_{\GL_{2}(\bbR)}(\widetilde{\mathbb P}^1_\bbR)
$
is the 
 isomorphism in Remark \ref{Wh for GL_2(R)}.
Indeed, if 
$((\calE_\bbH,\iota_\bbH),(\calE_\bbR,\iota_\bbR),\phi)\in\on{Hecke}_{\eta,a}$
has relative position $r_A(\phi|_D)$ in the double coset of the central element $\mu(u)=uI_2\in \tilde LG_A$, then~\eqref{[n]} implies that 
the pullbacks of $\calE_\bbH$
and $\calE_\bbR$ along the ramified covering 
$[2]:\mathbb P^1\to\mathbb P^1, z\to z^2$
admit a modification
$[2]^*\phi:[2]^*\calE_\bbH|_{\mathbb G_m}\cong [2]^*\calE_\bbR|_{\mathbb G_m}$
on $\mathbb G_m=\mathbb P^1\setminus\{0,\infty\}$ with relative position 
$(1,1)$ at the ramification points $\{0,\infty\}$. This implies $[2]^*\calE_\bbR\cong[2]^*\calE_\bbH\otimes\omega^{-1}$ 
and hence $\calE_\bbR\cong\calE_\bbH\otimes\omega^{-1/2}$
for the underlying $\GL_2$-bundles.
From the lists in Example \ref{GL_2(R)}
and Example \ref{O(-1)}, 
 it follows that $(\calE_\bbR,\iota_\bbR)\cong(\calE_\bbH\otimes\omega^{-1/2},\iota_\bbH\otimes j_{\omega^{-1/2}})$ as $\GL_2(\bbR)$-bundles
 and the equivalence $\on{Hk}_{\eta,0,A}(\tilde\chi_a,-)$
 is given by pull-push along 
 the graph of the isomorphism $\tau$.

\end{example}

\section{Matsuki equivalence for loop groups}\label{Duality}
In this section we fix a finite subgroup $A\subset Z_{tor}^{\theta_0}=Z_{tor}^{\eta_0}$.
\subsection{Matsuki duality for loop groups}
According to \cite[Theorem 4]{CY3}, there is a bijection 
\begin{equation}\label{bijection}
   |\Bun_G(\mathbb P^1)_{\eta,A}(\mathbb R)| \longleftrightarrow |G(\calO)\backslash X^\theta_A(F)|
\end{equation}
between 
$G(\calO)$-orbits in the extended loop symmetric space $L^\theta _AX(\mathbb C)=X^\theta_A(F)$
and isomorphism classes of extended 
$G$-bundles on the twistor $\mathbb P^1$ with central invariants in $A$,  called the Matsuki duality for loop groups.

In a forthcoming work \cite{CNY}
we will upgrade the Matsuki duality to an equivalence of categories:

\begin{thm}\label{AM}
There is an upgrade of the bijection~\eqref{bijection} to
an equivalence
\beq\label{Phi}
\Phi_{MD}:D_!(\Bun_G(\bbP^1)_{\eta,A})\cong D_c(L^+G\backslash L^\theta _AX)
\eeq
compatible with the Hecke action.
\end{thm}

\subsection{Koszul duality}

Let $\on{Coh}(TX^\vee[-1]/G_A^\vee)$
be the $\bC$-linear dg derived category of 
coherent complexes on $TX^\vee[-1]/G_A^\vee$,
where $G^\vee_A$ acts on $TX^\vee[-1]$  via the quotient map $G^\vee_A\to G^\vee$.
The proof of Lemma \ref{shifted} 
implies \[\on{Coh}(TX^\vee[-1]/G_A^\vee)\cong\on{Coh}(\on{Loc}_{G^L}(\widetilde{\mathbb P}^1_\bbR)_A).\]
On the other hand,
the Koszul duality implies that 
\beq\label{kd}
\on{Perf}(T^*X^\vee[2]/G_A^\vee)\cong
\on{Coh}(TX^\vee[-1]/G_A^\vee) .
\eeq
Combining the two equivalences, we obtain
\begin{lem}\label{KD}
There is an equivalence
\begin{equation}\label{KD A}
    \Phi_{KD}:\on{Perf}(T^*X^\vee[2]/G_A^\vee)\cong\on{Coh}(\on{Loc}_{G^L}(\widetilde{\mathbb P}^1_\bbR)_A)
\end{equation}
\end{lem}

%The Matsuki duality Theorem \ref{AM} (constructible side)
%and 
%Corollary \ref{KD} (spectral side)
%are the keys  to 
%connect twisted Relative Langlands duality 
%with geometric Langland for twistor $\bbP^1$.

\subsection{Whittaker normalization}
Combining the relative derived Satake equivalence,
Matsuki equivalence and Koszul duality, 
we obtain a version of geometric Langlands for twistor $\mathbb P^1$:
\begin{equation}\label{Lafforgue}
\Phi_{KD}\circ\Psi_{\theta,A}\circ\Phi_{MD}:
D_!(\Bun_G(\mathbb P^1)_{\eta,A})\cong
D_c(L^+G\backslash L^\theta_AX)\cong
\on{Perf}(T^*X^\vee[2]/G^\vee_A)\cong
\end{equation}
\[\cong
\on{Coh}(\on{Loc}_{G^L}(\widetilde{\mathbb P}^1_\bbR)_A).\]

We expect that the above equivalence is the same as the one in Conjecture \ref{extended twistor} constructed using the spectral action:
\begin{conjecture}\label{comp}
We have a commutative diagram of equivalences
\[\xymatrix{D_c(L^+G\backslash L_A^\theta X)\ar[r]^{\Psi_{\theta,A}}&\on{Perf}(T^*X^\vee[2]/G_A^\vee)\ar[d]_{\Phi_{KD}}^{\eqref{KD A}}\\
D_!(\Bun_G(\mathbb P^1)_{\eta,A})\ar[r]_{}^{\Psi_{\eta,A}\ \ }\ar[u]_{\Phi_{MD}}^{\eqref{Phi}}&\on{Coh}(\on{Loc}_{G^L}(\widetilde{\mathbb P}^1_\bbR)_A)}\]

\end{conjecture}

The above conjecture implies the following Whittaker normalization property of the relative derived Satake equivalence.

Recall the quasi-compact Whittaker sheaf 
$\on{Wh}_\eta\in D_!(\Bun_G(\mathbb P^1)_{\eta})\subset D_!(\Bun_G(\mathbb P^1)_{\eta,A})$ and  the structure sheaf 
$\mathcal O_{\on{Loc}_{G^L}(\widetilde{\mathbb P}^1_\bbR)}\in \on{Coh}(\on{Loc}_{G^L}(\widetilde{\mathbb P}^1_\bbR))\subset \on{Coh}(\on{Loc}_{G^L}(\widetilde{\mathbb P}^1_\bbR)_A)$. 

\begin{conjecture}\label{Wh norm}
The relative derived Satake equivalence 
\[\Psi_{\theta,A}: D_c(L^+G\backslash L_A^\theta X)\cong \on{Perf}(T^*X^\vee[2]/G_A^\vee)\]
satisfies the following Whittaker normalization property:
The composed equivalence \[\Phi_{KD}\circ\Psi_{\theta,A}\circ\Phi_{MD}:
D_!(\Bun_G(\mathbb P^1)_{\eta,A})\cong \on{Coh}(\on{Loc}_{G^L}(\widetilde{\mathbb P}^1_\bbR)_A)\]
sends the quasi-compact Whittaker sheaf $\on{Wh}_\eta$ to the structure sheaf $\mathcal O_{\on{Loc}_{G^L}(\widetilde{\mathbb P}^1_\bbR)}.$
\end{conjecture}

\begin{remark}
Conjecture \ref{Wh norm} can be viewed as the real-group analogue of \cite[Conjecture 2.3]{La}.
 \end{remark}

\section{Examples}\label{Examples}
We establish the relative derived Satake equivalence and its loop rotation equivariant version, as formulated in Conjectures \ref{relative derived} and \ref{TW}, for the quasi-split blocks on the spectral side. In particular, these results provide a relative Langlands dual realization of the cotangent bundles of quasi-split symmetric spaces and the corresponding categories of Harish-Chandra modules. We also establish instances of twistor Langlands, as formulated in Conjecture \ref{GL for twistor}, for the real forms $\on{U}(p,q)$, $\GL_1(\bbH)$, and $\GL_2(\bbR)$.

\subsection{Quasi-split blocks}
In this section we 
assume $G$ is semisimple and simply connected
and hence $G^\vee$ is adjoint.
Recall that we fix a distinguished involution 
$\theta_0$ of $G$
and a compatible quasi-compact conjugation $\eta_0=\theta_0\circ\eta_{0,c}$.
Let $X^\vee=\{g\in G^\vee|g\theta^\vee(g)=e\}$ be the dual symmetric space associated to the dual involution $\theta^\vee=\on{Ad}_{\rho_{ad}(-1)}\circ\on{Chev}\circ\theta_0^\vee$.

Consider the quasi-split symmetric space orbit 
$X^\vee_{e}\cong G^\vee/K^\vee\subset X^\vee$
in~\eqref{G/K}.
If $\theta^\vee_0=id$ is trivial, then 
$(G^\vee,K^\vee_{})$ is a split symmetric pair.
If $\theta^\vee_0\neq id$ is non-trivial, 
then $(G^\vee,K^\vee_{})$ is a quasi-split but non-split symmetric pair (see \cite[Example 1.2]{C} for a complete list).

Let $\IC_e\in\on{Perv}(L^+G\backslash L^\theta X)$
be the IC-complex of the closed $L^+G$-orbit $L^+G\cdot e$ through
the base point $e\in L^\theta X$.  This object has a canonical double loop rotation equivariant
lift, also denoted $\IC_e$.
Let $\on{Perv}(L^+G\backslash L^\theta X)_e\subset \on{Perv}(L^+G\backslash L^\theta X)$, 
$D_c(L^+G\backslash L^\theta X)_e\subset D_c(L^+G\backslash L^\theta X)$,
and $D_c(L^+G\rtimes\widetilde{\mathbb G}_m\backslash L^\theta X)_e\subset D_c(L^+G\rtimes\widetilde{\mathbb G}_m\backslash L^\theta X)$
be the full subcategories generated by $\IC_e$ under the 
Hecke action.

The following results establish the 
relative derived Satake equivalence in Conjecture \ref{relative derived}
and its loop rotation version
in Conjecture \ref{TW}
 for the quasi-split blocks:

\begin{thm}\label{qs}
(1) There is an equivalence 
\[D_c(L^+G\backslash L^\theta X)_e\cong\on{Perf}(T^*X^\vee_{e}[2]/G^\vee) \]
compatible with the action of 
derived Satake equivalence.

(2) 
There is an equivalence 
\[D_c(L^+G\rtimes\widetilde{\mathbb G}_m\backslash L^\theta X)_e\cong\on{Perf}(U_\hbar(\fg^\vee),K^\vee_{})\]
compatible with the action of 
double loop rotation derived Satake equivalence. 
\end{thm}
\begin{proof}
Part (1) is established in \cite[Theorem 1.2]{C}, where the techniques developed in \cite{G2} play a crucial role in the proof.
 We deduce Part (2) from Part (1).
 Let $\on{Reg}_{G^\vee}\in\on{Ind}(\on{Rep}(G^\vee))$ be the regular representation of $G^\vee$ and 
let \[E_\hbar=\on{RHom}_{\on{Ind}D_c(L^+G\rtimes\widetilde{\mathbb G}_m\backslash L^\theta X)}(\IC_e,\on{Reg}_{G^\vee}\star\IC_e)\]
\[(resp.\ \  E=\on{RHom}_{\on{Ind}D_c(L^+G\backslash L^\theta X)}(\IC_e,\on{Reg}_{G^\vee}\star\IC_e))\]
be the dg extension algebra for 
$D_c(L^+G\rtimes\widetilde{\mathbb G}_m\backslash L^\theta X)$
 (resp. $D_c(L^+G\backslash L^\theta X)$).
The purity \cite[Theorem 35]{CY2} of $\IC$-complexes in $\on{Perv}_\delta(L^+G\rtimes\widetilde{\mathbb G}_m\backslash L^\theta X)\cong \on{Perv}_\delta(L^+G\backslash L^\theta X)$ 
implies that 
the dg algebra $E_\hbar$  is formal and
flat over 
$\mathbb C[\hbar]\cong\on{H}^*_{\widetilde{\mathbb G}_m}(\on{pt})$, $\on{deg}(\hbar)=2$, and it follows from
a general argument using 
the Barr–Beck–Lurie theorem 
that there is an equivalence
\[D_c(L^+G\rtimes\widetilde{\mathbb G}_m\backslash L^\theta X)_e\cong\on{Perf}(E_\hbar/G^\vee)^{\on{weak}}\]
where $\on{Perf}(E_\hbar/G^\vee)^{\on{weak}}$ is the 
dg category of $G^\vee$-weakly
equivariant perfect dg-modules over
$E_\hbar$ (see, e.g.,
\cite[Theorem 4.8]{C}).
Thus we reduce to showing that there is an isomorphism
\begin{equation}\label{}
    E_\hbar\cong
    D_{X^\vee_{e},\hbar}.
\end{equation}
where $\Gamma(X^\vee_{e},\mathcal D_{X^\vee_{e},\hbar})=D_{X^\vee_{e},\hbar}$ is the $\mathbb C[\hbar]$-algebra of asymptotic differential operators on $X^\vee_{e}$.

To this end, 
note that 
$E$ is formal and there is an isomorphism
$E\cong\bigoplus_{i\geq 0} H^{2i}(E)\cong\calO(T^*X^\vee_{e})$.
It implies 
there is an isomorphism 
$E_\hbar\cong\bigoplus_{i\geq 0} H^{2i}(E_\hbar)$ with
$H^0(E_\hbar)\cong H^0(E)\cong\mathcal O(X^\vee_{e})$,
and $E_\hbar/\hbar E_\hbar\cong E\cong\mathcal O(T^*X^\vee_{e})$. Moreover,
the
action of the derived Satake category gives rise to a 
$\mathbb C[\hbar]$-linear graded algebra homomorphism, the quantum moment map
\[\mu_{\hbar}:U_\hbar(\frak g^\vee)\to E_\hbar\]
satisfying  $[\mu_\hbar(v),w]=\hbar v(w)$
and  $\mu=\mu_\hbar/\hbar:\mathcal O(\fg^{\vee,*})\to\mathcal O(T^*X^\vee_{e})$ is the moment map.
From the classification of twisted differential operators on homogeneous spaces in \cite[Chapter I, Section 2, Theorem 2.4]{M}, there exists a $K^\vee_{}$-equivariant Lie algebra character $\chi:\frak k^\vee_{}\to\frak k^\vee_{}/[\frak k^\vee_{\
},\frak k^\vee_{
}]\to\bC$, and an isomorphism 
\[E_\hbar\cong D_{X^\vee_{e},\hbar}^\chi\]
compatible with quantum moment maps, where 
$D_{X^\vee_{e},\hbar}^\chi$ is the 
$\mathbb C[\hbar]$-algebra of asymptotic $\chi$-twisted differential operators on $X^\vee_{e}\cong G^\vee/K^\vee$. Thus we further reduce to showing that $\chi=0$. For this we recall the following characterization of $\chi$: 
The homogeneous degree-two piece has the symbol sequence
\[
0\longrightarrow\hbar\mathcal O(X_e^\vee)
\longrightarrow H^2(E_\hbar)
\stackrel{s}{\longrightarrow}\Gamma(X_e^\vee,T_{X_e^\vee})
\longrightarrow0.
\]
where $s$ is the symbol map.
For any
 $v\in\fk^\vee_{}$, 
 the symbol of $\mu_\hbar(v)$ vanishes in the fiber $T_{X^\vee_{e}}|_e$ at the unit $e\in X^\vee_e$, thus 
 we have 
$\mu_\hbar(v)|_{e}\in\hbar\calO(X^\vee_{e})|_{e}\cong\hbar\mathbb C, f\to f(e)$
and the character $\chi$ is characterized by 
\begin{equation}\label{chi}
    \mu_\hbar(v)|_{e}=\hbar\chi(v)\in\hbar\bC.
\end{equation}
Since  $(T^\vee,B^\vee)$ is $\theta^\vee$-stable,
according to \cite[Lemma 3.2]{A}, there is an involution \
\begin{equation}\label{C^vee}
C^\vee=\on{Ad}_{g_{C^\vee}}\circ\on{Chev}_{G^\vee}\in\on{Aut}(G^\vee)
\end{equation}
in the inner class of $\on{Chev}_{G^\vee}$, 
called the real Chevalley involution, 
such that $C^\vee\circ\theta^\vee=\theta^\vee\circ C^\vee$ and $C^\vee(t)=t^{-1}$ for $t\in T^\vee$. 
Consider the 
 $(G^\vee,C^\vee)$-equivariant automorphism 
\[(C^\vee)^*:\calO(G^\vee/K^\vee)\cong\calO(G^\vee/K^\vee)\]
 induced by the map
$C^\vee:G^\vee/K^\vee\cong G^\vee/K^\vee,\ \ gK^\vee\to C^\vee(g)K^\vee$.
We claim that the automorphism 
$(C^\vee)^*$ of 
$\calO(G^\vee/K^\vee)\cong H^0(E_\hbar)\subset E_\hbar$ above admits an extension to
 a
 $\mathbb C[\hbar]$-linear $(G^\vee,C^\vee)$-equivariant automorphism 
\[
    \alpha_{C^\vee}:E_\hbar\cong E_{\hbar}
\]
satisfying
$\alpha_{C^\vee}\circ\mu_\hbar=\mu_\hbar\circ (dC^\vee)$.
Assume the claim for the moment. 
Then, since $C^\vee(e)=e$, $\alpha_{C^\vee}$ induces an automorphism $\alpha_{C^\vee}|_e:E_\hbar|_e\cong E_\hbar|_e$ at the fiber at $e$ 
and, applying to~\eqref{chi}, we obtain
\[\hbar\chi(dC^\vee(v))=\mu_\hbar(dC^\vee(v))|_e=\alpha_{C^\vee}|_e(\mu_\hbar(v)|_e)=\alpha_{C^\vee}|_e(\hbar\chi(v))=\hbar\chi(v)\]
and hence 
\begin{equation}\label{symmetry}
    \chi(dC^\vee(v))=\chi(v),\ \ v\in\fk^\vee
\end{equation}
Since $(\ft^\vee)^{\theta^\vee}\to\fk^\vee\to \fk^\vee/[\fk^\vee,\fk^\vee]$ is surjective 
and $dC^\vee=-1$ on $\ft^\vee$, we conclude that $\chi(v)=-\chi(v)$ for $v\in\fk^\vee$ and hence $\chi=0$.

Proof of the claim. 
The Chevalley involution $\on{Chev}_G$  commutes with $\theta_0$
and hence induces a $(LG,\on{Chev}_G)$-equivariant automorphism of $L^\theta X$ preserving the closed orbit 
$L^+G\cdot e$. Thus it gives rise to a
$\bC[\hbar]$-linear
$(G^\vee,\on{Chev}_{G^\vee})$-equivariant automorphism
$\alpha_{\on{Chev}_{G^\vee}}:E_\hbar\cong E_\hbar$
satisfying $\alpha_{\on{Chev}_{G^\vee}}\circ\mu_\hbar=\mu_\hbar\circ (d\on{Chev}_{G^\vee})$. Then the 
composition of $\alpha_{\on{Chev}_{G^\vee}}$ with the action of $g_{C^\vee}$ in~\eqref{C^vee} gives rise to a 
$\bC[\hbar]$-linear
$(G^\vee,C^\vee)$-equivariant automorphism
\begin{equation}\label{contrauction}
\alpha_{C^\vee}=g_{C^\vee}\circ\alpha_{\on{Chev}_{G^\vee}}:E_\hbar\cong E_\hbar
\end{equation}
satisfying \[\alpha_{C^\vee}\circ\mu_\hbar=\mu_\hbar\circ (\on{Ad}_{g_{C^\vee}}\circ d\on{Chev}_{G^\vee})=\mu_\hbar\circ (dC^\vee).\] It remains to check that the 
$\alpha_{C^\vee}|_{E_\hbar^0}=(C^\vee)^*$
on the sub-algebra $H^0(E_\hbar)\cong\calO(G^\vee/K^\vee)$.
Note that the composition $(C^\vee)^*\circ\alpha_{C^\vee}^{-1}|_{H^0(E_\hbar)}$ is a  $G^\vee$-equivariant automorphism of $\calO(G^\vee/K^\vee)$.
Since any such map is induced by  an element in 
$\on{Aut}_{G^\vee}(G^\vee/K^\vee)\cong N_{G^\vee}(K^\vee)/K^\vee$, the desired property follows from the fact that $N_{G^\vee}(K^\vee)/K^\vee=e$ when $G^\vee$ is adjoint (see, e.g., \cite[Proposition 2.11]{MM}).

\end{proof}

\begin{remark}
 In a forthcoming revision of \cite{C}, we will extend Theorem \ref{qs} to arbitrary reductive groups $G$.
\end{remark}

\subsection{The $\on{U}(p,q)$-case}
Consider
the case $G=\GL_{n}$ and $\theta_0=id$. 
We have
\[L^\theta X(\bC)=\GL_n(\bC((t)))/\GL_n(\bC((t^2)))\]
and the dual symmetric space 
\[X^\vee\cong X^\vee_{e}\cong  \on{GL}_{n}/\on{O}_{n}\] 
is a single orbit. 
The corresponding conjugation $\eta_0=\eta_{0,c}$ is the 
compact conjugation with
compact real form $G_\bbR=\on{U}(n)$.
According to Example \ref{O(-1)}, we have 
\[\Bun_{\GL_n}(\mathbb P^1)_{\eta_c}\cong
  \Bun_{\on{U}(n)}(\widetilde{\mathbb P}^1_\bbR)\cong\Bun_{\on{U}(p,q)}(\widetilde{\mathbb P}^1_\bbR)\]
    for any $p+q=n$.

We have the following important instance of 
relative derived Satake equivalence
and geometric Langlands on twistor $\bbP^1$:

\begin{thm}\label{U(p,q)}
    (1) There is an equivalence 
\[D_c(L^+\GL_{n}\backslash L^\theta X)\cong
\on{Perf}(T^*(\on{GL}_{n}/\on{O}_{n})[2]/\on{GL}_{n}) \]
compatible with the action of 
derived Satake equivalence.

(2) 
There is an equivalence 
\[D_c(L^+\GL_{n}\rtimes\widetilde{\mathbb G}_m\backslash L^\theta X)\cong\on{Perf}(U_\hbar(\mathfrak{gl}_{n}),\on{O}_{n})\]
compatible with the action of 
double loop rotation derived Satake equivalence 

(3)
There is an equivalence
\[D_!(\Bun_{\on{U}(p,q)}(\widetilde{\mathbb P}^1_\bbR))\cong \on{Coh}(\on{Loc}_{(\on{GL}_{n})^L}(\widetilde{\mathbb P}^1_\bbR))\]
compatible with the Hecke actions.
\end{thm}
\begin{proof}
(1) 
According to \cite[Remark 4.7]{C}, 
Theorem \ref{qs} (1)  holds true under the weaker assumption that 
$G^{\theta_0}$
is connected and $K^\vee\cong (G^\vee)^{\theta^\vee}$ acts transitively on the set of regular nilpotent elements in $\frak p^*$.
Our case $(G=\GL_n,\theta_0=id,K^\vee\cong\on{O}_n)$
satisfies the assumption and hence 
\[D_c(L^+\GL_{n}\backslash L^\theta X)_e\cong\on{Perf}(T^*(\on{GL}_{n}/\on{O}_{n})[2]/\on{GL}_{n}).\]
Since every finite-dimensional irreducible algebraic representation of a $K^\vee=\on{O}_n$ occurs as a direct summand of the restriction of a finite-dimensional representation of $G^\vee=\GL_n$ 
(see, e.g., \cite[Proposition 2.21(b)]{DM}), Theorem  \ref{ABSat} implies
\[D_c(L^+\GL_{n}\backslash L^\theta X)_e\cong D_c(L^+\GL_{n}\backslash L^\theta X).\]
Part (1) follows.  

(2) The same proof as in the simply connected case shows that $E_\hbar\cong D_{X^\vee,\hbar}^\chi$.
The difference now is that 
$\on{Aut}_{\GL_n}(\GL_n/\on{O}_n)\cong N_{\GL_n}(\on{O}_n)/\on{O_n}=Z(\GL_n)\on{O}_n/\on{O_n}\cong\mathbb G_m$
is non-trivial and thus the 
automorphism $\alpha_{C^\vee}$ in~\eqref{contrauction} might not be equal to $(C^\vee)^*$ when restricted to
 $H^0(E_\hbar)\cong\calO(G^\vee/K^\vee)$.
However, from the above description of $\on{Aut}_{\GL_n}(\GL_n/\on{O}_n)$ we see that 
the difference 
 $
(C^\vee)^*\circ\alpha_{C^\vee}^{-1}|_{E_\hbar^0}$
is induced by pull-back along the  right action of a central element $z_{C^\vee}\in Z(\GL_n)$.
Thus the composition of $\alpha_{C^\vee}$ with the action of $z_{C^\vee}$ defines a 
$\bC[\hbar]$-linear
$(\GL_n,C^\vee)$-equivariant automorphism
\[\alpha_{C^\vee}'=z_{C^\vee}\circ \alpha_{C^\vee}:E_\hbar\to E_\hbar\]
satisfying 
$\alpha_{C^\vee}'|_{E_\hbar^0}=(C^\vee)^*$
and 
\[\alpha'_{C^\vee}\circ\mu_\hbar=\mu_\hbar\circ(\on{Ad}_{z_{C^\vee}}\circ dC^\vee)=\mu_\hbar\circ (dC^\vee).\]
Then we can follow the same argument as in the simply connected case to conclude that $\chi=0$.

(3) It follows from part (1) and~\eqref{Lafforgue}.

\end{proof}

\subsection{The $\on{GL}_1(\bbH)$ and $\GL_2(\bbR)$-cases}
Let $G=\GL_2$, $J=J_2$, and $\theta_0(g)=Jg^{-t}J^{-1}$, with $G^{\theta_0}\cong\on{Sp}_2\cong\SL_2$
and 
real form $\GL_1(\bbH)\cong\bbH^\times$ as in Example~\ref{GL_n}.
Let $s=\operatorname{diag}(-1,1)$ and let $T^\vee$ be the diagonal
torus. By Example~\ref{example GL_n dual}(3),
$\theta^\vee=\operatorname{Ad}_s$ and the dual symmetric space is given by
\[
 X^\vee=X^\vee_{e}\sqcup X^\vee_+\sqcup X^\vee_-,\qquad
 X^\vee_{e}\simeq\GL_2/T^\vee,\quad
 X^\vee_\pm=\{\pm s\}.
\]

The action of the central element $-I\in Z(\GL_2)$ on equivariant complexes gives
Hecke-stable summands
\[
 D_c(L^+\GL_2\backslash L^\theta X)
 =D_c(L^+\GL_2\backslash L^\theta X)_+
  \oplus D_c(L^+\GL_2\backslash L^\theta X)_-.
\]
\[(resp.\ \ 
 D_c(L^+\GL_2\rtimes\widetilde{\mathbb G}_m \backslash L^\theta X)
 =D_c(L^+\GL_2\rtimes\widetilde{\mathbb G}_m\backslash L^\theta X)_+
  \oplus D_c(L^+\GL_2\rtimes\widetilde{\mathbb G}_m\backslash L^\theta X)_-)
\]
On the equal-exponent orbit $\calO_{a,a}$, write $\calL_+=\underline{\mathbb C}$ and $\calL_-=\mathrm{sgn}$.
The description of equivariant local systems on spherical orbits in Example \ref{example GL_2 abelian} implies:

\begin{lemma}\label{objects}
\begin{enumerate}[(1)]
\item $D_c(L^+\GL_2\backslash L^\theta X)_+$ 
(resp. $D_c(L^+\GL_2\rtimes\widetilde{\mathbb G}_m\backslash L^\theta X)_+$) is generated by
\[
\IC(\calO_{2m}),\ \IC(\calO_{a,a},\calL_{\pm}),\ 
\IC(\calO_{a,b}, \calL_{0,0}),\ \IC(\calO_{a,b},\calL_{1,1})
\]
\item $D_c(L^+\GL_2\backslash L^\theta X)_-$ 
(resp. $D_c(L^+\GL_2\rtimes\widetilde{\mathbb G}_m\backslash L^\theta X)_-$) is generated by
\[
\IC(\calO_{a,b},\calL_{1,0}),\ 
\IC(\calO_{a,b},\calL_{0,1}).
\]
\end{enumerate}
\end{lemma}
\begin{proof}
Indeed, 
the central element $-I_2$ acts trivially on the local systems $\calL_\pm$, $\calL_{0,0},\calL_{1,1}$
and by $-1$ on $\calL_{1,0}$
and $\calL_{0,1}$.
\end{proof}

Part (1) of Lemma \ref{objects}
implies the desired equivalence for the quasi-split block:

\begin{lemma}\label{+block}
\begin{enumerate}[(1)]
\item There is an equivalence
\[
 D_c(L^+\GL_2\backslash L^\theta X)_+
 \simeq
 \on{Perf}(T^*(\GL_2/T^\vee)[2]/\GL_2),
\]
compatible with the derived Satake equivalence.
\item There is an equivalence
\[
 D_c(L^+\GL_2\rtimes\widetilde{\mathbb G}_m\backslash L^\theta X)_+
 \simeq \on{Perf}(U_\hbar(\mathfrak{gl}_2),T^\vee),
\]
compatible with the loop rotation derived Satake equivalence.
\end{enumerate}

\end{lemma}
\begin{proof}
(1)
Since $\IC_e=\IC(\calO_0)\in D_c(L^+\GL_2\backslash L^\theta X)_+$,
we have 
$D_c(L^+\GL_2\backslash L^\theta X)_e\subset D_c(L^+\GL_2\backslash L^\theta X)_+$.
On the other hand,
the explicit bijection in Example \ref{K-types} implies that $D_c(L^+\GL_2\backslash L^\theta X)_e$ contains $\IC(\calO_{2m}),\ \IC(\calO_{a,a},\calL_{\pm}),\ 
\IC(\calO_{a,b}, \calL_{0,0}),\ \IC(\calO_{a,b},\calL_{1,1})$ and part (1) of 
Lemma \ref{objects} implies
$D_c(L^+\GL_2\backslash L^\theta X)_e=D_c(L^+\GL_2\backslash L^\theta X)_+$.
Thus we reduce to showing $D_c(L^+\GL_2\backslash L^\theta X)_e
 \simeq
 \on{Perf}(T^*(\GL_2/T^\vee)[2]/\GL_2)$. 
For this, it suffices to show that 
there is a $\GL_2\times\mathbb G_m$-equivariant 
$\calO(\frak{gl}_2)$-algebra
isomorphism\footnote{
The set of regular nilpotent elements in $\fp^*$ consists of non-zero matrices $\begin{pmatrix}
0& a \\
 b   & 0
\end{pmatrix}$ with $ab=0$, and there are two orbits under the conjugation action of the diagonal torus $T^\vee$. Thus we can't apply directly \cite[Remark 4.7]{C}
to conclude the isomorphism.}
\[E\cong\calO(T^*(\GL_2/T^\vee)).\]
Since $\GL_2^{\theta_0}=\SL_2$ is connected, the 
same 
$L^+\GL_2^\theta$-equivariant cohomology computation 
in \cite[Proposition 3.2 and Theorem 4.5]{C}
shows that there is a Hopf algebra 
isomorphism
\begin{equation}\label{J_SL2}
    \on{H}^*_{L^+\GL_2^\theta}(\Gr_{\GL_2}^\theta,\omega)\cong\calO(J_{\SL_2})
\end{equation}
and a
$\GL_2\times\mathbb G_m$-equivariant 
$\calO(\frak{gl}_2)$-algebra
isomorphism
 \begin{equation}\label{E=J}
     E\cong 
    \on{R\Gamma}^*_{L^+\GL_2^\theta}(\Gr_{\GL_2}^\theta, f^!\on{Reg}_{\GL_2})\cong  \end{equation}
    \[\cong
     (\on{H}^*_{L^+\GL_2^\theta}(\Gr_{\GL_2},\on{Reg}_{\GL_2})\otimes_{\on{H}_{L^+\GL_2^\theta}^*(\on{pt})}\on{H}^*_{L^+\GL_2^\theta}(\Gr^\theta_{\GL_2},\omega))^{\on{H}^*_{L^+\GL_2^\theta}(\Gr_{\GL_2},\omega)}\cong\]
     \[\cong
     \calO(\GL_2\times J_{\SL_2})^{J_{\GL_2}|_{\fc_{\SL_2}}}\]
here 
$\Gr_{\GL_2}^\theta=L\GL^\theta_2/L^+\GL_2^\theta$
is the twisted affine Grassmannian,
$f:\Gr_{\GL_2}^\theta=L\GL^\theta_2/L^+\GL_2^\theta\hookrightarrow\Gr_{\GL_2}$
is the natural embedding, and 
\[J_{\SL_2}=\{j'=(h',x)\in\SL_2\times\mathbb A^1|h'\begin{pmatrix}
0& x \\
 1   & 0
\end{pmatrix}(h')^{-1}=\begin{pmatrix}
0& x \\
 1   & 0
\end{pmatrix}\}\]
\[
J_{\GL_2}|_{\fc_{\SL_2}}=J_{\GL_2}\times_{\fc_{\GL_2}}\fc_{\SL_2}=
\{j=(h,x)\in\GL_2\times\mathbb A^1|h\begin{pmatrix}
0& x \\
 1   & 0
\end{pmatrix}h^{-1}=\begin{pmatrix}
0& x \\
 1   & 0
\end{pmatrix}\}\]
are the group schemes of regular centralizers for $\SL_2$ and $\GL_2$, and $J_{\GL_2}|_{\fc_{\SL_2}}$ acts on $\GL_2\times J_{\SL_2}$ by the formula 
$j\cdot (g,j')=(gh^{-1},\on{Nm}(j)j')$,
where $\on{Nm}:
J_{\GL_2}|_{\fc_{\SL_2}}\to J_{\SL_2}, (h,x)\to (h\theta^\vee(h^{-1}),x)$
is the norm map in \cite[Equation (2.5)]{C}.

We claim that there is an equivariant 
isomorphism
\begin{equation}\label{explicit}
    \GL_2\times J_{\SL_2}/J_{\GL_2}|_{\fc_{SL_2}}\cong T^*(\GL_2/T^\vee)\setminus\{\text{zero section}\}
\end{equation}
and hence together with~\eqref{E=J} and Hartogs's theorem, we get the desired isomorphism
\[E\cong\calO(T^*(\GL_2/T^\vee)\setminus\{\text{zero section}\})\cong\calO(T^*(\GL_2/T^\vee)).\]
Proof of the claim. 
  We will identify $T^*(\GL_2/T^\vee)$
as a closed subvariety of $\GL_2\times \frak{gl}_2$ through the closed embedding
\begin{equation}\label{embedding}
    T^*(\GL_2/T^\vee)\cong \GL_2\times^{T^\vee}\fp^*\hookrightarrow
\GL_2\times\frak{gl}_2\ \ [g,v]\to(h=g\theta^\vee(g)^{-1},w=gvg^{-1}) 
\end{equation}   
so that the moment map is given by the projection on the $\frak{gl}_2$-factor.
Then a direct computation shows that the base change of the moment map along the
Kostant section $\kappa:\fc_{\SL_2}\cong\mathbb A^1\to\frak{gl}_2, x\to \begin{pmatrix}
0& x \\
 1   & 0
\end{pmatrix}$
is given by 
\[T^*(\GL_2/T^\vee)\times_{\frak{gl}_2}\fc_{\SL_2}=\{(h,x)\in\GL_2\times\mathbb A^1|\on{det}(h)=1,\ h\begin{pmatrix}
0& x \\
 1   & 0
\end{pmatrix}h^{-1}=\begin{pmatrix}
0& x \\
 1   & 0
\end{pmatrix}\}=
J_{\SL_2}\]
where $J_{\GL_2}|_{\fc_{\SL_2}}$ acts on $J_{\SL_2}$ via the norm map, and the natural action map
\[
    \GL_2\times J_{\SL_2}\cong\GL_2\times T^*(\GL_2/T^\vee)\times_{\frak{gl}_2}\fc_{SL_2}\to T^*(\GL_2/T^\vee),\  (g,h,x)\to (gh\theta^\vee(g^{-1}),g\kappa(x)g^{-1})
\]
induces the desired isomorphism in~\eqref{explicit}.
\\

(2) Similarly, we have $D_c(L^+\GL_2\rtimes\widetilde{\mathbb G}_m\backslash L^\theta X)_e=D_c(L^+\GL_2\rtimes\widetilde{\mathbb G}_m\backslash L^\theta X)_+$ and we reduce to showing $E_\hbar=D_{X^\vee,\hbar}$. The same argument as in the simply connected case
shows that $E_\hbar=D^\chi_{X^\vee,\hbar}$
and we need to show $\chi=0$.
The automorphism group $\on{Aut}_{\GL_2}(\GL_2/T^\vee)$
is generated by the right action of $n=\begin{pmatrix}
0& 1 \\
 1   & 0
\end{pmatrix}\in N_{\GL_2}(T^\vee)$
and hence the 
automorphism $\alpha_{C^\vee}$ in~\eqref{contrauction} might or might not be equal to $(C^\vee)^*$ when restricted to
 $H^0(E_\hbar)\cong\calO(\GL_2/T^\vee)$.
If they are equal then the same argument as before implies $\chi=0$.
Otherwise, the difference $(C^\vee)^*\circ\alpha_{C^\vee}^{-1}|_{H^0(E_\hbar)}=n^*$ is induced by pull-back along the right action of $n$. 
 We claim that there is a
$\bC[\hbar]$-linear  
$\GL_2$-equivariant automorphism
\begin{equation}\label{beta}
    \beta_\hbar:E_\hbar\cong E_\hbar
\end{equation}
such that $\beta_\hbar\circ\mu_\hbar=\mu_\hbar$
and $\beta_\hbar=n^*$ on $E_\hbar^0\cong\calO(\GL_2/T^\vee)$. Then the composition
\[\alpha_{C^\vee}'=\beta_\hbar\circ\alpha_{C^\vee}:E_\hbar\cong E_\hbar\]
will have the property $\alpha_{C^\vee}'|_{H^0(E_\hbar)}=(C^\vee)^*$ and 
\[\alpha_{C^\vee}'\circ\mu_\hbar=\beta_\hbar\circ\alpha_{C^\vee}\circ\mu_\hbar=\beta_\hbar\circ\mu_\hbar\circ(dC^\vee)=\mu_\hbar\circ(dC^\vee)\]
and we  conclude $\chi=0$ by the same argument as in the simply connected case.\footnote{Since $n=\begin{pmatrix}
0& 1 \\
 1   & 0
\end{pmatrix}$ is a non-central element in $\GL_2$, we can't use the modification $\alpha'_{C^\vee}=n\circ\alpha_{C^\vee}$ as in the $\on{U}(p,q)$-case in Theorem \ref{U(p,q)} (2) to conclude that $\chi=0$.}

Proof of the claim.
By \cite[Lemma 4.2]{C}, we have 
\begin{equation}\label{E_h}
E_\hbar\cong\on{R\Gamma}_{L^*\GL^\theta_2\rtimes\widetilde{\mathbb G}_m}(\Gr^\theta_{\GL_2},f^!\on{Reg}_{\GL_2}).
\end{equation}
On the other hand, according to \cite[Theorem 0.1]{PR}, we have 
\[\pi_0(\Gr_{\GL_2}^\theta)\cong\pi_1(\GL_2)_{\theta_0}\cong \mathrm X^*(Z(\GL_2^{\theta_0}))\cong \mathrm X^*(Z(\SL_2)).\]
Thus we get a decomposition 
$E_\hbar=\oplus_{\alpha\in\pi_0(\Gr_{\GL_2}^\theta)} E_{\hbar,[\alpha]}$,
where $E_{\hbar,[\alpha]}$ is the summand consisting of  classes supported on the component 
of $\Gr_{\GL_2,\alpha}^\theta\subset\Gr_{\GL_2}^\theta $; the brackets distinguish this component grading from the cohomological degree in $H^0(E_\hbar)$.
Set $z=-I_2\in Z(\SL_2)$ and define the desired 
automorphism~\eqref{beta}
to be the following 
$\bC[\hbar]$-linear  
$\GL_2$-equivariant automorphism 
\[\beta_\hbar:E_\hbar\cong E_
\hbar,\ \ \ 
\beta_\hbar|_{E_{\hbar,[\alpha]}}=\alpha(z)\on{Id}.\]
Note that, under the isomorphism~\eqref{E_h}, the quantum moment map $\mu_\hbar$ is given by $\mu_\hbar(v)=f^!v$ where $v\in\on{RHom}_{D(L^+\GL_2\backslash\Gr_{\GL_2})}(\IC_{\on{triv}},\IC_{\on{Reg}_{\GL_2}})$ and $\IC_{\on{triv}}$ is supported on the neutral 
component of $\Gr_{\GL_2}^\theta$, we have 
$\on{Im}(\mu_\hbar(v))\subset E_{\hbar,[0]}$ and hence 
 $\beta_\hbar\circ\mu_\hbar=\mu_\hbar$.
To check that $\beta_\hbar=n^*$ on $H^0(E_\hbar)=\calO(\GL_2/T^\vee)$, we observe that 
under the identification $E\cong\calO(GL_2\times J_{\SL_2})^{J_{\GL_2}|_{\fc_{\SL_2}}}$ in 
~\eqref{E=J}, the similar automorphism 
\[\beta:E\cong E,\ \ \beta|_{E_{[\alpha]}}=\alpha(z)\on{Id}\]
in the non-loop rotation setting, where $E_{[\alpha]}$ denotes the corresponding component summand, is induced by the action of $z$ on the $J_{\SL_2}$-factor.
Indeed, the last identification in~\eqref{E=J}
is induced by the isomorphism in~\eqref{J_SL2}
and it follows from the equivariant localization in \cite[Diagram (3.6)]{C} that 
the action $z^*$ on $\calO(J_{\SL_2})$
corresponds to multiplication by $\alpha(z)$
on the summand $\on{H}^*_{L^+\GL_2}(\Gr_{\GL_2,\alpha}^\theta,\omega)$, $\alpha\in\pi_0(\Gr_{\GL_2}^\theta)$.
Now since
 $z=-I_2=n\theta^\vee(n)^{-1}$ and 
the closed embedding 
$\GL_2\times^{T^\vee}\fp^*\to \GL_2\times\frak{gl}_2, [g,v]\to (h=g\theta^\vee(g)^{-1},w=gvg^{-1})$
in~\eqref{embedding}
sends $[gn,\on{Ad}_{n^{-1}}v]\to (hz,w)$. Thus the isomorphism
$(\GL_2\times J_{\SL_2})/J_{\GL_2}|_{\fc_{\SL_2}}\cong T^*(\GL_2/T^\vee)\setminus\{\text{zero section}\}$
in~\eqref{explicit} intertwines the action of $n\in\on{Aut}_{\GL_2}(\GL_2/T^\vee)$
 with 
the action of $z$ on the factor $J_{\SL_2}$.
Since $\beta=\beta_\hbar$ on $H^0(E_\hbar)=\calO(\GL_2/T^\vee)$,
we conclude that 
$\beta_{\hbar}|_{\calO(\GL_2/T^\vee)}=\beta
|_{\calO(\GL_2/T^\vee)}=n^*$. The claim follows.

\end{proof}

To deal with the compact block $D_c(L^+\GL_2\backslash L^\theta X)_-$
(resp. $D_c(L^+\GL_2\rtimes\widetilde{\mathbb G}_m\backslash L^\theta X)_-$), we observe the following cleanness property:
Consider the Hecke-compatible dimension 
theory $\delta$ in Example \ref{example GL_2 abelian}.
\begin{lemma}\label{cleanees}
The irreducible objects 
$\IC(\calO_{a,b},\calL_{1,0})$ and  
$\IC(\calO_{a,b},\calL_{0,1})$
in
$\on{Perv}_\delta(L^+\GL_2\backslash L^\theta X)_-$ are clean extensions.
\end{lemma}
\begin{proof}
Set $\IC_{a,b}^\epsilon=\IC(\calO_{a,b},\calL_\epsilon)$. We will establish the cleanness property by induction on $a-b\geq 1$.
Assume $a-b=1$. Then the only boundary orbit in 
the closure $\overline{\calO}_{a,a-1}$ is $\calO_{2a}$. The action of $-I_2$
on $\IC_{a,b}^\epsilon|_{\calO_{2a}}$
is $-1$. On the other hand, the orbit $\calO_{2a}$ has connected 
$\GL_2(\calO)$-stabilizer (see Example \ref{example GL_2 abelian}) and hence
$-I_2$ acts trivially on $\IC_{a,b}^\epsilon|_{\calO_{2a}}$. Thus we conclude that $\IC_{a,a-1}^\epsilon|_{\calO_{2a}}=0$ and $\IC_{a,a-1}^\epsilon$ is clean. 

 By induction, we assume that $\IC_{a,b}^\epsilon$ is clean.
 Consider the convolution 
 $\calF=V_{(1,0)}\star \IC_{a,b}^\epsilon$
 of the standard representation $V_{(1,0)}\cong\mathbb C^2\in\on{Irr}(\GL_2)$.
 Note that the support of $\calF$ 
 is contained in $\overline{\calO}_{a+1,b}$.
 We claim that 
 \[(i)\ \calF|_{\calO_{a+1,b}}\cong\calL_{\epsilon}[\delta_{\calO_{a+1,b}}]\ \ \ (ii)\ 
 \calF|_{\calO_{a,b+1}}\cong
 \begin{cases}
 \calL_{\epsilon}[\delta_{\calO_{a,b+1}}],\  \  a>b+1 \\
0,\ \ \ \ \ \ \ \ \ \ \ \ \   a=b+1
 \end{cases}\  (iii)\ \calF|_{\calO_{a',b'}}=0, \ \  a'<a\ \ \ \]
Since $\calF$ is a semi-simple perverse sheaf (Proposition \ref{semi}), (i) implies 
$\IC_{a+1,b}^\epsilon$ is a summand
$\calF=\IC_{a+1,b}^\epsilon\oplus\calF'$
and 
(ii) and (iii) imply
$\IC_{a+1,b}^\epsilon|_{\calO_{a,a}}=0$
if $a=b+1$ and $
\IC_{a+1,b}^\epsilon|_{\calO_{a',b'}}=0$. For $a>b+1$, 
we observe that 
$\IC_{a+1,b}^\epsilon|_{\calO_{a,b+1}}$
is a summand of $\calF|_{\calO_{a,b+1}}\cong\calL_\epsilon[\delta_{\calO_{a,b+1}}]$ and hence the only possible non-zero 
cohomology sheaf is in degree $-\delta_{\calO_{a,b+1}}$.
On the other hand, the characterization of $\IC$-complexes implies that 
$\mathscr H^{-\delta_{\calO_{a,b+1}}}(\IC_{a+1,b}^\epsilon|_{\calO_{a,b+1}})=0$
and 
thus $\IC_{a+1,b}^\epsilon|_{\calO_{a,b+1}}=0$.
Altogether, we see that $\IC_{a+1,b}^\epsilon=0$
on $\overline{\calO}_{a+1,b}\setminus \calO_{a+1,b}$
and hence is clean.

Proof of the claim.
Consider the convolution map
\[m:\Gr_{1,0}\tilde\times\calO_{a,b}=(L^+\GL_2\on{diag}(t,1)L^+\GL_2)\times^{L^+\GL_2}\calO_{a,b}\to\overline{\calO}_{a+1,b}.\]
The cleanness of $\IC_{a,b}^\epsilon$ implies that
\[\calF=V_{(1,0)}\star \IC_{a,b}^\epsilon\cong m_!(\underline{\mathbb C}_{\Gr_{1,0}}[1]\tilde\boxtimes\calL_\epsilon[\delta_{\calO_{a,b}}]).\]
Now a direct computation shows that the fiber of $m$
over the representatives $x_{a+1,b}$, $x_{a,b+1}$, $x_{a,a}$, $x_{a',b'}$ ($a'<a$) of the corresponding orbits are isomorphic to 
\[(i')\ m^{-1}(x_{a+1,b})\cong\on{pt}\ \ (ii')\ \ m^{-1}(x_{a,b+1})\cong\begin{cases}
\mathbb A^1, \ \ a>b+1\\
\mathbb G_m,\ \ \ a=b+1
\end{cases}\, (iii')\ m^{-1}(x_{a',b'})=\emptyset,\ a'<a\]
In addition, if $a=b+1$, the  restriction   $(\underline{\mathbb C}_{\Gr_{1,0}}\tilde\boxtimes\calL_\epsilon)|_{m^{-1}(x_{a,a})}$ 
is isomorphic to the order two quadratic  local system $\calL_{\on{sign}}$ on $m^{-1}(x_{a,a})\cong\mathbb G_m$. Parts (i) and (iii) of the claim follow from 
(i') and (iii').
For part (ii), when $a=b+1$, 
the 
vanishing of cohomology of the fiber
$\mathrm H_c^*(m^{-1}(x_{a,a}),\calL_{\on{sign}})\cong
\mathrm H_c^*(\mathbb G_m,\calL_{\on{sign}})=0$ 
implies 
\[\calF|_{\calO_{a,a}}=0.\]
For $a>b+1$, 
$\on{H}_c^*(m^{-1}(x_{a,b+1}),\mathbb C)\cong\on{H}_c^*(\mathbb A^1,\mathbb C)\cong\mathbb C[-2]$
and $\delta_{\calO_{a,b}}-1=
\delta_{\calO_{a,b+1}}=a-b$
implies
\[\calF|_{\calO_{a,b+1}}\cong m_!(\underline{\mathbb C}_{\Gr_{1,0}}\tilde\boxtimes\calL_\epsilon[\delta_{\calO_{a,b}}+1])|_{\calO_{a,b+1}}\cong\calL_{\epsilon}[\delta_{\calO_{a,b}}+1-2]\cong \calL_{\epsilon}[\delta_{\calO_{a,b+1}}].\]
The claim follows.

\end{proof}

\begin{remark}
Lemma \ref{cleanees}
is a special case of a more general cleanness property for non-quasi-split blocks, see \cite{CY5}.
\end{remark}

With the above cleanness property, we are able to deduce the desired equivalence for the compact block:

\begin{lemma}\label{-block}
\begin{enumerate}[(1)]
\item There is an equivalence
\[
 D_c(L^+\GL_2\backslash L^\theta X)_-
 \simeq\on{Perf}(\on{pt}/\GL^+_2)
        \oplus\on{Perf}(\on{pt}/\GL^-_2),
\]
compatible with the  derived Satake equivalence.
\item There is an equivalence
\[
 D_c(L^+\GL_2\rtimes\widetilde{\mathbb G}_m
                 \backslash L^\theta X)_-
 \simeq\on{Perf}(\mathbb C[\hbar],\GL_2)
       \oplus\on{Perf}(\mathbb C[\hbar],\GL_2),
\]
compatible with the loop rotation derived Satake equivalence.
\end{enumerate}

\end{lemma}
\begin{proof}
It follows from the 
pointwise purity of $\IC$-complexes in \cite[Theorem 31]{CY2}, the abelian Satake in 
 Theorem \ref{ABSat}, and the cleanness property that the compact block $
 D=D_c(L^+\GL_2\backslash L^\theta X)_-$ (resp. $D_{\hbar}=D_c(L^+\GL_2\rtimes\widetilde{\mathbb G}_m\backslash L^\theta X)_-$) 
 is generated by \[\calE=\IC(\calO_{0,-1},\calL_{1,0})\oplus
 \IC(\calO_{0,-1},\calL_{0,1})\]
 under the $\on{Rep}(\GL_2)$-Hecke action and 
 its dg extension algebra is formal and 
 is isomorphic to
 \[\on{Rhom}_{D}(\calE,\on{Reg}_{\GL_2}\star \calE)\cong
 \on{Ext}^*_{D}(\calE,\on{Reg}_{\GL_2}\star \calE)\cong
 \mathbb C\oplus\mathbb C\]
 \[(resp.\ \  \on{Rhom}_{D_\hbar}(\calE,\on{Reg}_{\GL_2}\star \calE)\cong\on{Ext}^*_{D_\hbar}(\calE,\on{Reg}_{\GL_2}\star \calE)\cong
 \mathbb C[\hbar]\oplus\mathbb C[\hbar]).\]
Parts (1) and (2) follow from a general 
Barr-Beck-Lurie
argument, see, e.g., \cite[Theorem 3.3]{C}.

\end{proof}

\begin{thm}\label{GL2 derived equivalences}
\begin{enumerate}
\item There is an equivalence
\[
 D_c(L^+\GL_2\backslash L^\theta X)\cong
 D_c(L^+\GL_2\backslash L^{\theta'}X)\cong
\on{Perf}(T^*X^\vee[2]/\GL_2)\cong\]
\[\cong\on{Perf}(T^*(\GL_2/T^\vee)[2]/\GL_2)\oplus
\on{Perf}(\on{pt}/\GL^+_2)
        \oplus\on{Perf}(\on{pt}/\GL^-_2)\]
compatible with the derived Satake equivalence 

\item There is an equivalence
\[
D_c\bigl((L^+\GL_2\rtimes\widetilde{\mathbb G}_m)
                   \backslash L^\theta X\bigr)
 \cong
 D_c(L^+\GL_2\rtimes\widetilde{\mathbb G}_m\backslash L^{\theta'}X)
 \cong\on{Perf}(\mathcal D_{X^\vee,\hbar}/G^\vee)^{\text{weak}}\cong
\]
\[\cong\on{Perf}(U_\hbar(\mathfrak{gl}_2),T^\vee)\oplus
\on{Perf}(\mathbb C[\hbar],\GL_2)
       \oplus\on{Perf}(\mathbb C[\hbar],\GL_2),\]
compatible with the  loop rotation derived Satake equivalence

\item There is an equivalence
\[
\begin{split}
 D_!(\Bun_{\GL_2(\bbR)}(\widetilde{\mathbb P}^1_\bbR))
 &\simeq D_!(\Bun_{\GL_1(\bbH)}(\widetilde{\mathbb P}^1_\bbR))\simeq\on{Coh}(\on{Loc}_{\GL_2^L}
                         (\widetilde{\mathbb P}^1_\bbR)),
\end{split}
\]
compatible with the Hecke actions.
\end{enumerate}
\end{thm}
\begin{proof}
Since the center of $\GL_2$ is connected the first equivalences in (1), (2), (3) follow from 
Lemma \ref{connected center local} and Lemma \ref{connected center global}.
The second equivalences in (1) and (2)
follow from Lemma \ref{+block} and Lemma \ref{-block}.
For (3), also apply the Matsuki equivalence in Theorem \ref{AM} and the Koszul equivalence in Lemma \ref{KD}.
\end{proof}

\end{document}